\documentclass[10pt]{article}
\usepackage[utf8]{inputenc}
\usepackage[left=1.25in,right=1.25in]{geometry}
\usepackage{epsfig}
\usepackage{array}
\usepackage{amssymb,amsmath,amsfonts,moresize}
\usepackage{graphicx,epstopdf} 
\usepackage{color,xcolor}
\usepackage{booktabs}
\usepackage{multirow}
\usepackage{amstext} % for \text macro
\usepackage{array}   % for \newcolumntype macro
\usepackage{amsthm}
\usepackage{float}
\usepackage{authblk}
\usepackage[normalem]{ulem}
\usepackage{hyperref}

\newtheorem{theorem}{Theorem}
\newtheorem{lemma}[theorem]{Lemma}

\usepackage{appendix}
\newcommand{\note}[1]{#1}
\newcommand{\edit}[1]{#1}

\title{High-order centered finite differences with local compatibility
boundary conditions for the KdV equation}

\author{Nour G. Al Hassanieh\thanks{Lebanese American University (LAU),
School of Arts and Sciences, Department of Computer Science and
Mathematics, Beirut, Lebanon.
(\texttt{nour.alhassanieh@lau.edu.lb})}
\qquad
Ralph Lteif\thanks{Lebanese American University (LAU),
School of Arts and Sciences, Department of Computer Science and
Mathematics, Byblos, Lebanon.
Corresponding author (\texttt{ralph.lteif@lau.edu.lb}).}}

\begin{document}
%\tableofcontents
\maketitle
\noindent

\begin{abstract}
We develop local compatibility boundary condition (LCBC) closures
for second-, fourth-, and sixth-order centered finite difference
discretizations of the Korteweg--de Vries equation on a bounded
interval. The solution is prescribed at both endpoints, and its
first spatial derivative is prescribed at the right endpoint.
The closures compute ghost values from local polynomials constrained
by the prescribed boundary data, compatibility conditions derived
from the equation, and neighboring interior values. This construction
retains the centered stencils at every interior grid point. For the second-order spatial discretization with LCBC closures,
we prove stability of the linearization about the zero solution
by constructing a tridiagonal energy matrix that yields a
mesh-independent bound. For the fourth- and sixth-order
linearizations, we obtain analogous bounds on the grids tested
using numerically constructed banded energy matrices. Tests with a manufactured
solution, a single soliton, and a two-soliton collision exhibit the
expected spatial convergence rates.  Compared with polynomial
extrapolation of the same degree, the sixth-order LCBC closure yielded \edit{a smaller maximum error over the run} and remained stable over a wider range of time steps. Further experiments reproduce the edge trajectories and envelopes predicted by modulation theory for a dispersive shock
wave and capture trains of solitary waves generated by
time-dependent boundary data.
\end{abstract}


\section{Introduction}
The Korteweg--de Vries (KdV) equation is a fundamental nonlinear dispersive equation originally derived to describe the propagation of small-amplitude long waves in shallow water~\cite{Korteweg1895}. It also arises in various areas of physics, including plasma physics and internal wave dynamics~\cite{crighton_applications_1995}. The balance between weak nonlinearity and dispersion gives rise to solitary waves~\cite{Hirota1971},
soliton interactions~\cite{yoneyama_korteweg-vries_1984}, and dispersive shock
waves~\cite{GurevichPitaevskii1973}.
The equation admits explicit solitary-wave and multi-soliton
solutions~\cite{Hirota1971,MARCHANT2004,Evans2010} and possesses
several conserved quantities on the real line under suitable decay
conditions~\cite{MiuraGardnerKruskal1968}. For the KdV equation on a bounded interval, the third-order spatial
derivative requires a careful choice of boundary conditions. In this
work, we prescribe the solution at both endpoints and its first
spatial derivative at the right endpoint. This configuration falls
within the well-posedness framework of Bona et al.~\cite{Bona2003}. 

Finite difference methods for the KdV equation date back to the
pioneering periodic computations of Zabusky and
Kruskal~\cite{ZabuskyKruskal1965}. On a bounded interval, the main
difficulty is to construct difference approximations at the grid points
next to the boundaries, where the stencil of the third derivative extends
outside the domain. Shen et al.~\cite{Shen2020} constructed two schemes
that are second-order accurate in time and first-order accurate in space,
and Wang and Sun~\cite{Wang2021} obtained a second-order scheme by
introducing an intermediate variable that reduces the order of the spatial
derivatives. Higher orders have been obtained in several ways. Cheng and
Wang~\cite{ChengWang2021} used a change of variables to make the boundary
conditions homogeneous and then applied a fourth-order finite difference
scheme. He et al.~\cite{HeHuChen2025} considered homogeneous boundary
conditions and combined centered differences with an extrapolation
technique to obtain a three-level linearized scheme that is sixth-order
accurate in space and second-order accurate in time. Lindeberg et
al.~\cite{lindeberg_high_2021} used high-order summation-by-parts
operators with simultaneous approximation terms (SBP--SAT), which impose
the boundary conditions weakly through penalty terms. They established
discrete energy estimates and examined the accuracy of the method during
solitary-wave interaction with the boundary. In these high-order schemes, the boundary conditions are thus either made homogeneous by a change of variables, assumed to be homogeneous, or imposed weakly.

Other methods, such as spectral \note{and finite element} methods, have also been developed for
KdV problems on finite intervals. For example, Ma and
Sun~\cite{MaSun2001} derived error estimates for a
Legendre--Petrov--Galerkin method, \note{and Shen~\cite{Shen2003} formulated a dual-Petrov--Galerkin method
in which the trial and test functions satisfy the homogeneous
boundary conditions and their dual counterparts, respectively. Sang and Wu~\cite{SangWu2024} combined a Legendre--Petrov--Galerkin
discretization in space with a Legendre--tau discretization in time
and established stability and error estimates for homogeneous
boundary data. For nonhomogeneous boundary data, Mu\~noz
Grajales~\cite{MunozGrajales2021} used a finite element discretization
in space coupled with second-order implicit time stepping.}

In this paper, we treat the boundaries of the KdV
equation with the local compatibility boundary conditions (LCBC)
method~\cite{AlHassanieh2022}. High-order accurate centered finite
differences need solution values at ghost points outside the domain near
each boundary. The LCBC method computes these values from a local
polynomial at each boundary. The polynomial is determined by the
boundary conditions, a few interior values, and compatibility boundary
conditions (CBCs)~\cite{HenshawKreissReyna1994}. CBCs are obtained by
differentiating a boundary condition in time and using the PDE to replace
time derivatives by spatial derivatives. The ghost values are then the
values of the polynomial at the ghost points.

The LCBC method has several advantages. For example,
the interior stencil is used unchanged up to the boundary, the ghost
values are accurate to the order of the scheme, and the boundary closure
incorporates the PDE through the CBCs. The method also fits directly into
ghost-point finite difference codes, including those on overlapping
grids.

The KdV equation poses two difficulties for the LCBC
approach. First, the boundary conditions are asymmetric: one is imposed
at the left endpoint and two at the right. At the left endpoint, the
boundary condition and the CBCs cannot determine all the ghost values,
and the missing information must come from the interior solution.
Second, the nonlinear term makes the higher-order CBCs nonlinear. We
propose LCBC closures that address both difficulties: interior values in
the local polynomial supply the missing information at the left
endpoint, and the nonlinear CBCs are solved by a short fixed-point
iteration.

We develop LCBC closures for centered finite difference
discretizations of the KdV equation of orders two, four, and six. For
the second-order scheme linearized about zero, we prove uniform stability
by constructing a tridiagonal energy matrix that yields an energy
estimate with a grid-independent constant. For the fourth- and sixth-order
schemes, we construct banded energy matrices numerically and obtain
similar energy estimates on all grids tested. Combined with the explicit third-order
Adams--Bashforth method, the schemes converge at their design orders for
a manufactured solution, a single soliton, and a two-soliton collision. For the two-soliton test case, the sixth-order LCBC closure yields \edit{a smaller maximum error over the run} and allows a wider range of stable time steps compared to polynomial extrapolation of the same degree. The schemes also reproduce a dispersive shock wave and trains of solitary
waves generated by time-dependent boundary data, in agreement with
modulation theory and earlier computations.

The paper is organized as follows.
Section~\ref{sec:kdv} states the initial--boundary value problem and its
energy identity. Section~\ref{sec:space} presents the centered finite
difference discretization, the CBCs, and the LCBC closures of orders two,
four, and six. In Section~\ref{sec:lcbc-stability}, we prove the uniform
stability of the linearized second-order scheme; the construction of its
energy matrix is given in Appendix~\ref{app:lcbc2-construction-H}.
Section~\ref{sec:time-integration} describes the time integration with
the third-order Adams--Bashforth method. Section~\ref{sec:numerics}
presents the numerical results: convergence tests, a comparison with
polynomial extrapolation, numerical stability tests for the fourth- and
sixth-order schemes, a dispersive shock wave, and solitary waves
generated by boundary data. Section~\ref{sec:conclusion} concludes the
paper.

\section{The KdV initial--boundary value problem}
\label{sec:kdv}
In this paper we consider the initial--boundary value problem of the KdV equation posed on a finite domain $(0,1)$
\begin{equation}\label{eq:kdv-ibvp}
\begin{cases}
u_t + 6u u_x + u_{xxx} = f(x,t),
    & 0 < x < 1,\quad t > 0,\\
u(x,0) = \edit{u^0}(x),
    & 0 \le x \le 1,\\
u(0,t) = g_0(t),\qquad u(1,t) = g_1(t),
    & t > 0,\\
u_x(1,t) = g_2(t),
    & t > 0.
\end{cases}
\end{equation}
Here, $u(x,t)$ represents the free-surface displacement from its
undisturbed level at position $x$ and time $t$, and subscripts denote
partial derivatives. The second and third terms on the left hand side of the first equation of~\eqref{eq:kdv-ibvp} are called the nonlinear term and the dispersion term, respectively. The initial profile
$\edit{u^0}$ and the boundary data $g_0$, $g_1$, and $g_2$ are prescribed smooth
functions. Here, $f$ is a forcing term introduced to accommodate manufactured solutions for numerical verification and is set to zero otherwise.

We prescribe the solution at both endpoints and its spatial derivative
at the right endpoint. To see how this choice controls the $L^2$ energy,
set $g_0=g_1=0$, multiply the KdV equation by $u$, and integrate by
parts~\cite{lindeberg_high_2021}. This gives
\begin{equation}\label{eq:kdv-energy}
\frac{\mathrm{d}}{\mathrm{d}t}
\left(\frac12\int_0^1 u(x,t)^2\,\mathrm{d}x\right)
= \frac12 u_x(1,t)^2 - \frac12 u_x(0,t)^2.
\end{equation}
Thus, the homogeneous right-endpoint condition $u_x(1,t)=0$
eliminates the positive boundary contribution and makes the energy
nonincreasing.

On the real line, the KdV equation admits an exact solitary wave solution~\cite{Hirota1971,MARCHANT2004,Evans2010} of the form
\begin{equation}\label{eq:kdv-solitary-wave}
u(x,t)
= \frac{c}{2}\operatorname{sech}^{2}
  \left(\frac{\sqrt{c}}{2}(x-ct-x_c)\right),
\qquad c>0.
\end{equation}
The wave is initially centered at $x_c$ and propagates to the right at
speed $c$, retaining its shape and amplitude $c/2$. 
\section{Spatial discretization of the KdV equation}
\label{sec:space}
We discretize \eqref{eq:kdv-ibvp} using centered finite differences over the uniform grid $x_j = jh$, $j = 0, 1, \dots, N$, where $h = 1/N$ is the step-size in space and $N+1$ is the number of discrete points. 

Setting the grid function $u_j(t)\approx u(x_j,t)$ for $j = 0, \dots, N$, we approximate $u_x$  and $u_{xxx}$ using the centered operators $D_{1}^{(p)}$  and $D_3^{(p)}$ given by
\begin{equation}\label{eq:Doperators}
  D_1^{(p)} u_j = \frac{1}{\delta_{1}\,h}
  \sum_{i=1}^{p/2} \alpha_i \left(u_{j+i} - u_{j-i}\right), \qquad 
  D_3^{(p)} u_j = \frac{1}{\delta_{3}\,h^3}
  \sum_{i=1}^{\frac{p}{2}+1} \beta_i \left(u_{j+i} - u_{j-i}\right)
\end{equation}
with integer weights $\alpha_i$, $\beta_i$ and integer denominators
$\delta_1$, $\delta_3$, all depending on $p$ and listed in
Table~\ref{tab:stencils}.

\begin{table}[!htbp]
\centering\small
\caption{Weights of the centered operators in~\eqref{eq:Doperators} for $p = 2, 4, 6$.}
\label{tab:stencils}
\begin{tabular}{@{}c cl cl@{}}
\toprule
$p$ & $\delta_1$ & $\alpha_1, \alpha_2, \alpha_3$
    & $\delta_3$ & $\beta_1, \beta_2, \beta_3, \beta_4$\\
\midrule
2 & 2  & $1$            & 2   & $-2,\ 1$               \\
4 & 12 & $8,\ -1$       & 8   & $-13,\ 8,\ -1$         \\
6 & 60 & $45,\ -9,\ 1$  & 240 & $-488,\ 338,\ -72,\ 7$ \\
\bottomrule
\end{tabular}
\end{table}

%%% The semi-discrete scheme at the interior
At the interior nodes, the semi-discrete scheme is
\begin{equation}\label{eq:semidiscrete}
  \frac{\mathrm{d} u_j}{\mathrm{d} t} = -6\,u_j\,D_1^{(p)} u_j - D_3^{(p)} u_j + f(x_j,t),
  \qquad j = 1, \dots, N-1,
\end{equation}
with $u_0(t) = g_0(t)$, $u_N(t) = g_1(t)$ and $u_j(0) = u(x_j,0)$.
At the nodes $j = 1, \dots, p/2$ and $j = N - p/2, \dots, N-1$, the
operator $D_3^{(p)}$ involves additional points, \textit{ghost points},
$u_{-p/2}, \dots, u_{-1}$ and $u_{N+1}, \dots, u_{N+p/2}$, outside the
grid. Additional numerical conditions are needed to determine the values of ghost points. For this, we use compatibility boundary conditions.

%%% Compatibility boundary conditions
\subsection{Compatibility boundary conditions}\label{sec:cbc}

Compatibility boundary conditions (CBCs) \cite{HenshawKreissReyna1994} provide extra conditions to evaluate solution values at boundary ghost points. CBCs are obtained by differentiating a
boundary condition in time and using the PDE to replace the time
derivatives of $u$ by spatial derivatives. 

For example, at the left boundary, differentiating $u(0,t) = g_0(t)$ once in time
and using~\eqref{eq:kdv-ibvp} gives the first left CBC
\begin{equation}\label{eq:cbcL1}
  u_{xxx}(0,t) + 6\,g_0\,u_x(0,t) = -\,g_0'(t) + f(0,t).
\end{equation}
Differentiating~\eqref{eq:cbcL1} again in time, and replacing time derivatives by spatial derivatives gives a second CBC
at $x = 0$,
\begin{equation}\label{eq:cbcL2}
  \partial_x^6 u + 12\,g_0\,\partial_x^4 u + 24\,u_x u_{xxx} + 18\,u_{xx}^2
  + 36\,g_0^2\,u_{xx} + 36\,g_0\,u_x^2 - 6\,g_0'\,u_x
  = g_0'' - f_t + 6\,g_0\,f_x + f_{xxx} .
\end{equation}
%Condition~\eqref{eq:cbcL2} is nonlinear in the derivatives $u_x$ and
%$u_{xx}$ at the boundary.

Similarly, at the right boundary, differentiating $u(1,t) = g_1(t)$ in time and
using $u_x(1,t) = g_2(t)$ gives the first right CBC
\begin{equation}\label{eq:cbcR1}
  u_{xxx}(1,t) = -\,g_1'(t) + f(1,t) - 6\,g_1 g_2.
\end{equation}
The second CBC comes from 
differentiating $u_x(1,t) = g_2(t)$ in time and using the PDE in \eqref{eq:kdv-ibvp} to substitute spatial derivatives for the time derivatives
\begin{equation}\label{eq:cbcR2}
  \partial_x^4 u(1,t) + 6\,g_1\,u_{xx}(1,t) = -\,g_2'(t) + f_x(1,t) - 6\,g_2^2(t) .
\end{equation}

Classically, discretizing the boundary conditions and CBCs to appropriate accuracy yields numerical
boundary conditions to evaluate the solution at ghost points.
In particular, discretizing each derivative $\partial_x^{\edit{\ell}} u$, where $\edit{\ell}$ is the order of the derivative,
to some order $r$, determines solution values at ghost points to $O(h^{r+\edit{\ell}})$.
Since ghost values accurate to $O(h^{p+1})$ suffice, each condition
may be discretized to order $r = p + 1 - \edit{\ell}$, so that conditions on higher
derivatives may be discretized to lower order. For example, for $p = 4$ at the right
boundary, we discretize $u_x(1,t) = g_2$ to order four
and the CBC~\eqref{eq:cbcR1} for $u_{xxx}$ to second
order; this yields two equations for the two ghost values $u_{N+1}$ and
$u_{N+2}$.

At the left boundary, however, the discrete CBCs are not enough to determine the ghost values. The single boundary condition, $u_0 = g_0$, involves no
ghost values, and there is only one CBC for $p = 2, 4$ and two for $p = 6$. Since the scheme needs $p/2$ ghost values and any centered approximation of $u_{xxx}$ in~\eqref{eq:cbcL1} involves at least $u_{-1}$ and $u_{-2}$, the discrete conditions involve more ghost values than there
are equations to determine them.

The LCBC method~\cite{AlHassanieh2022} provides a systematic way to apply high-order boundary closures.
Boundary conditions, CBCs, and interior solution values are
used to determine a local polynomial at each boundary whose degree is
at least equal to the order of accuracy of the scheme.
Ghost solution values are then determined by evaluating this polynomial at the ghost points.
In particular, the interior values supply the information that the CBCs leave undetermined at the left boundary.
\subsection{The LCBC method}\label{sec:lcbc}

At each boundary, the LCBC method constructs a local polynomial
approximation of the solution and evaluates it at the ghost points. At the
left boundary, let
\begin{equation}\label{eq:lcbc-poly-left}
  P_{\mathrm{L}}(x) = \sum_{\edit{\ell}=0}^{d} \frac{\edit{a_\ell}}{\edit{\ell}!}\, x^{\edit{\ell}} ,
\end{equation}
where the coefficients $\edit{a_\ell}$ approximate $\partial_x^{\edit{\ell}} u(0,t)$; at the right
boundary, $P_{\mathrm{R}}$ is defined analogously in powers of $x - 1$. We determine the coefficients $\edit{a_\ell}$ by requiring that the polynomial satisfy the
boundary conditions and the CBCs, and
interpolate the discrete solution at a few adjacent interior grid points. The degree
$d$ and the number of interpolated values are chosen so that the resulting
linear system for the coefficients is uniquely solvable and the ghost
values are accurate to $O(h^{p+1})$.

\subsubsection{Second-order closure}\label{sec:lcbc2}

For $p = 2$, the scheme~\eqref{eq:semidiscrete} requires one ghost value
at each boundary, $u_{-1}$ and $u_{N+1}$.

At the left boundary, the CBC~\eqref{eq:cbcL1} involves the third
derivative of $u$, so that $P_{\mathrm{L}}$ must be at least cubic. We take
$d = 3$ and determine the four coefficients from
\begin{subequations}\label{eq:lcbc2-left}
\begin{align}
  P_{\mathrm{L}}(0) &= g_0, \label{eq:lcbc2-left-bc}\\
  P_{\mathrm{L}}'''(0) + 6\,g_0\,P_{\mathrm{L}}'(0) &= -\,g_0' + f(0,t), \label{eq:lcbc2-left-cbc}\\
  P_{\mathrm{L}}(x_j) &= u_j, \qquad j = 1, 2. \label{eq:lcbc2-left-int}
\end{align}
\end{subequations}
Conditions~\eqref{eq:lcbc2-left-bc} and~\eqref{eq:lcbc2-left-cbc} are the
boundary condition and the CBC~\eqref{eq:cbcL1} imposed on the polynomial.
The system~\eqref{eq:lcbc2-left} is uniquely solvable provided
$1 + 2\,g_0 h^2 \ne 0$, which holds for $h$ sufficiently small, and the
ghost value $u_{-1} = P_{\mathrm{L}}(x_{-1})$ is given by
\begin{equation}\label{eq:lcbc2-ghost}
  u_{-1} = 3g_0 - 3u_1 + u_2 - h^3 a_3, \qquad
  a_3 = \frac{-\,g_0' + f(0,t)
        - 3\,g_0\left(-3g_0 + 4u_1 - u_2\right)/h}{1 + 2\,g_0 h^2} .
\end{equation}
The first three terms in~\eqref{eq:lcbc2-ghost} correspond to quadratic
extrapolation through $g_0$, $u_1$ and $u_2$; the last term incorporates
the CBC. For a smooth solution, $P_{\mathrm{L}}$ approximates $u$ to
$O(h^4)$ near $x = 0$, and hence $u_{-1}$ is accurate to $O(h^4)$.

At the right boundary, the two boundary conditions determine the value and
the first derivative of $P_{\mathrm{R}}$ at $x = 1$. We take $d = 2$ and
determine the three coefficients from
\begin{equation}\label{eq:lcbc2-right}
  P_{\mathrm{R}}(1) = g_1, \qquad P_{\mathrm{R}}'(1) = g_2, \qquad
  P_{\mathrm{R}}(x_{N-1}) = u_{N-1},
\end{equation}
which gives
\begin{equation}\label{eq:lcbc2-right-ghost}
  u_{N+1} = P_{\mathrm{R}}(x_{N+1}) = u_{N-1} + 2h\,g_2 ,
\end{equation}
accurate to $O(h^3)$. The ghost value~\eqref{eq:lcbc2-right-ghost}
coincides with that given by the centered second-order approximation of
$u_x(1,t) = g_2$; for $p = 2$, the LCBC method and the classical approach
therefore yield the same closure at the right boundary.

\subsubsection{Fourth-order closure}\label{sec:lcbc4}

For $p = 4$, two ghost values are required at each boundary. At the left
boundary, $P_{\mathrm{L}}$ is a quartic determined by
\begin{equation}\label{eq:lcbc4-left}
  P_{\mathrm{L}}(0) = g_0, \qquad
  P_{\mathrm{L}}'''(0) + 6\,g_0\,P_{\mathrm{L}}'(0) = -\,g_0' + f(0,t), \qquad
  P_{\mathrm{L}}(x_j) = u_j, \quad j = 1, 2, 3,
\end{equation}
which is uniquely solvable provided $1 + g_0 h^2 \ne 0$. 

At the right
boundary, $P_{\mathrm{R}}$ is a quartic determined by the two boundary
conditions, the CBC~\eqref{eq:cbcR1} and two interior values,
\begin{equation}\label{eq:lcbc4-right}
  P_{\mathrm{R}}(1) = g_1, \quad P_{\mathrm{R}}'(1) = g_2, \quad
  P_{\mathrm{R}}'''(1) = a_3, \quad
  P_{\mathrm{R}}(x_{N-j}) = u_{N-j}, \quad j = 1, 2,
\end{equation}
with $a_3 = -\,g_1' + f(1,t) - 6\,g_1 g_2$, which gives
\begin{equation}\label{eq:lcbc4-right-ghost}
  u_{N+\edit{i}} = u_{N-\edit{i}} + 2\edit{i}h\,g_2 + \frac{(\edit{i}h)^3}{3}\,a_3, \qquad \edit{i} = 1, 2.
\end{equation}
As for $p = 2$, this coincides with the classical closure. The ghost values
at both boundaries are accurate to $O(h^5)$.

\subsubsection{Sixth-order closure}\label{sec:lcbc6}

For $p = 6$, three ghost values are required at each boundary, and both
$P_{\mathrm{L}}$ and $P_{\mathrm{R}}$ are of degree six. At the left
boundary, $P_{\mathrm{L}}$ is determined by
\begin{equation}\label{eq:lcbc6-left}
  P_{\mathrm{L}}(0) = g_0, \qquad
  \text{\eqref{eq:cbcL1} and \eqref{eq:cbcL2} for } P_{\mathrm{L}}
  \text{ at } x = 0, \qquad
  P_{\mathrm{L}}(x_j) = u_j, \quad j = 1, \dots, 4.
\end{equation}

Since~\eqref{eq:cbcL2} is nonlinear in $a_1$ and $a_2$, we
solve~\eqref{eq:lcbc6-left} by fixed-point iteration, lagging one factor of $a_1$ or
$a_2$ in each of the nonlinear terms. Each iteration requires the solution of a
linear $7 \times 7$ system, and in all of our computations the iteration
converged in at most seven iterations. 

At the right boundary,
$P_{\mathrm{R}}$ is determined by
\begin{equation}\label{eq:lcbc6-right}
  P_{\mathrm{R}}(1) = g_1, \quad P_{\mathrm{R}}'(1) = g_2, \quad
  \eqref{eq:cbcR1}\text{ and }\eqref{eq:cbcR2}\text{ for } P_{\mathrm{R}} \text{ at } x = 1, \quad
  P_{\mathrm{R}}(x_{N-j}) = u_{N-j}, \quad j = 1, 2, 3,
\end{equation}
which is linear and uniquely solvable provided $85 - 18\,g_1 h^2 \ne 0$.
The ghost values at both boundaries are accurate to $O(h^7)$.

% \section{Stability of the KdV centered-difference scheme with LCBC}
\section{\edit{Linear stability of the semi-discrete schemes}}
\label{sec:lcbc-stability}
In this section, we study the stability of the semi-discrete scheme~\eqref{eq:semidiscrete} linearized about the zero solution with LCBC closures and homogeneous boundary and $f=0$. The corresponding initial--boundary
value problem is
\begin{equation}\label{eq:lcbc-stab-linear}
\begin{cases}
u_t+u_{xxx}=0, & 0<x<1,\quad t>0,\\
u(x,0)=\edit{u^0}(x), & 0\le x\le 1,\\
u(0,t)=u(1,t)=u_x(1,t)=0, & t>0.
\end{cases}
\end{equation}
% At the continuous level, multiplication by $u$ and integration by
% parts yield
% \[
% \frac{\mathrm d}{\mathrm dt}
% \left(\frac12\int_0^1 u(x,t)^2\,\mathrm dx\right)
% =-\frac12 u_x(0,t)^2.
% \]
We seek a discrete energy that inherits the dissipative character of~\eqref{eq:kdv-energy}
and controls the grid solution uniformly under mesh refinement.

We construct such an energy and prove uniform stability for the second-order scheme in Section~\ref{sec:lcbc2-uniform-stability}. For the fourth- and sixth-order schemes, energies of the same banded form, constructed numerically in Section~\ref{sec:num-stability}, bound the solution growth uniformly on all grids tested.

\subsection{Uniform stability of the second-order scheme}
\label{sec:lcbc2-uniform-stability}

\paragraph{Semi-discrete problem.} 
Let $N\ge3$, $h=1/N$. The vector of interior values is
\[
\mathbf u(t)=(u_1(t),\ldots,u_{N-1}(t))^{\mathsf T}.
\]
For the second-order scheme, define \edit{$D_N\in\mathbb R^{(N-1)\times(N-1)}$} by
\begin{equation}\label{eq:lcbc2-stab-stencil}
(D_N\mathbf w)_j
=w_{j+2}-2w_{j+1}+2w_{j-1}-w_{j-2},
\qquad 1\le j\le N-1,
\end{equation}
where the boundary and ghost values are eliminated through
\begin{equation}\label{eq:lcbc2-stab-ghosts}
w_0=w_N=0,\qquad
w_{-1}=-3w_1+w_2,\qquad
w_{N+1}=w_{N-1}.
\end{equation}
Thus, the semi-discrete problem is
\begin{equation}\label{eq:lcbc2-stab-ode}
\frac{\mathrm d\mathbf u}{\mathrm dt}=L_N\mathbf u,\qquad
\mathbf u(0)=\mathbf u^0,\qquad
L_N=-\frac{D_N}{2h^3}.
\end{equation}
With $s=t/(2h^3)$ and $\mathbf v(s)=\mathbf u(2h^3s)$, we have
\begin{equation}\label{eq:lcbc2-stab-scaled}
\frac{\mathrm d\mathbf v}{\mathrm ds}=-D_N\mathbf v,
\qquad
\mathbf v(s)=e^{-sD_N}\mathbf u^0,
\qquad
e^{tL_N}=e^{-sD_N}.
\end{equation}

The boundary closures prevent a direct dissipation estimate in the
Euclidean norm. For $N\ge 4$, the leading $2\times2$ principal block
of $D_N+D_N^{\mathsf T}$ has entries $6$ and $0$ on the diagonal
and $-1$ off the diagonal, so its determinant is negative.
Hence $D_N+D_N^{\mathsf T}$ is indefinite, and the identity
\[
\frac{\mathrm d}{\mathrm ds}\|\mathbf v(s)\|_2^2
=-\mathbf v(s)^*(D_N+D_N^{\mathsf T})\mathbf v(s)
\]
shows that the Euclidean norm can increase for some initial
vectors. We therefore use a quadratic energy with a
tridiagonal weight.

Set $\theta=1/(N-2)$ and define the real symmetric matrix $H_N$ by
\begin{equation}\label{eq:lcbc2-stab-H}
\begin{aligned}
(H_N)_{jj} &= 6+(j-1)\theta, && 1\le j\le N-1,\\
(H_N)_{j,j+1}=(H_N)_{j+1,j} &= -1+(j-1)\theta,
&& 1\le j<N-1,
\end{aligned}
\end{equation}
with all other entries zero. The construction of these coefficients
is given in Appendix~\ref{app:lcbc2-construction-H}. The modified
energy is
\[
\edit{\mathcal E}(s)=\mathbf v(s)^*H_N\mathbf v(s).
\]
\begin{theorem}[Uniform stability of the second-order scheme]
\label{thm:lcbc2-uniform-stability}
Let $L_N$ be the semi-discrete operator defined in
\eqref{eq:lcbc2-stab-ode} with the homogeneous boundary and ghost
values in \eqref{eq:lcbc2-stab-ghosts}. Then
\begin{equation}\label{eq:lcbc2-stab-bound}
\|e^{tL_N}\|_2\le\sqrt{2},
\qquad t\ge0,\quad N\ge3,
\end{equation}
where $\|\cdot\|_2$ denotes the induced Euclidean matrix norm.
\end{theorem}
To prove the theorem, we first show that $\edit{\mathcal E}(s)$ is uniformly comparable
to $\|\mathbf v(s)\|_2^2$. We then derive an exact dissipation identity
and use it to show that $\edit{\mathcal E}(s)$ is nonincreasing.
\begin{lemma}[Uniform bounds on the energy matrix]
\label{lem:lcbc2-stab-H-bounds}
For every $N\ge3$, the matrix $H_N$ defined in
\eqref{eq:lcbc2-stab-H} satisfies
\begin{equation}\label{eq:lcbc2-stab-H-bounds}
4\|\mathbf w\|_2^2
\le \mathbf w^*H_N\mathbf w
\le 8\|\mathbf w\|_2^2,
\qquad \mathbf w\in\mathbb C^{N-1}.
\end{equation}
\end{lemma}

\begin{proof}
Write $\edit{\mu_j}=(H_N)_{jj}$ for $1\le j\le N-1$ and
$\edit{\nu_j}=(H_N)_{j,j+1}$ for $1\le j<N-1$, and set $\edit{\nu_0}=\edit{\nu_{N-1}}=0$. Since
\[
\mathbf w^*H_N\mathbf w
=\sum_{j=1}^{N-1} \edit{\mu_j}|w_j|^2
 +2\sum_{j=1}^{N-2}\edit{\nu_j}\operatorname{Re}
   \bigl(\overline{w_j}w_{j+1}\bigr),
\]
the inequality
\[
2|\edit{\nu_j}|\,|w_j|\,|w_{j+1}|
\le |\edit{\nu_j}|\bigl(|w_j|^2+|w_{j+1}|^2\bigr)
\]
gives
\[
\sum_{j=1}^{N-1}(\edit{\mu_j}-\edit{R_j})|w_j|^2
\le \mathbf w^*H_N\mathbf w
\le \sum_{j=1}^{N-1}(\edit{\mu_j}+\edit{R_j})|w_j|^2,
\qquad \edit{R_j}=|\edit{\nu_{j-1}}|+|\edit{\nu_j}|.
\]
At $j=1$, the lower and upper coefficients are $5$ and $7$,
respectively. At $j=N-1$, they are $7-\theta$ and $7+\theta$.
For $2\le j\le N-2$, we have
\[
\edit{\mu_j}-\edit{R_j}=4+(3j-4)\theta,\qquad
\edit{\mu_j}+\edit{R_j}=8-(j-2)\theta.
\]
Since $0<\theta\le1$, we obtain $\edit{\mu_j}-\edit{R_j}\ge4$ and $\edit{\mu_j}+\edit{R_j}\le8$
for every $j$. Substitution into the quadratic-form bounds proves
\eqref{eq:lcbc2-stab-H-bounds}.
\end{proof}

\begin{lemma}[Exact dissipation identity]
\label{lem:lcbc2-dissipation-identity}
Let $W_N=H_ND_N+D_N^{\mathsf T}H_N$ and define
\[
B_L=
\begin{pmatrix}
32-2\theta & -8+\theta\\
-8+\theta & 2+2\theta
\end{pmatrix},
\qquad
B_R=
\begin{pmatrix}
2\theta & -\theta\\
-\theta & 14+2\theta
\end{pmatrix}.
\]
For $N\ge 4$ and $\mathbf w\in\mathbb C^{N-1}$, set
$\mathbf w_L=(w_1,w_2)^{\mathsf T}$ and
$\mathbf w_R=(w_{N-2},w_{N-1})^{\mathsf T}$. Then
\begin{equation}\label{eq:lcbc2-stab-dissipation}
\mathbf w^*W_N\mathbf w
=
\mathbf w_L^*B_L\mathbf w_L
+\mathbf w_R^*B_R\mathbf w_R
+2\theta\sum_{j=0}^{N-3}|w_{j+3}-w_j|^2,
\end{equation}
where $w_0=w_{N}=0$. For $N=3$, we have $\theta=1$ and
\begin{equation}\label{eq:lcbc2-stab-dissipation-smallest}
W_N=B_L+B_R=\begin{pmatrix}32&-8\\-8&20\end{pmatrix}.
\end{equation}
\end{lemma}

\begin{proof}
For $N\ge 4$, direct multiplication using
\eqref{eq:lcbc2-stab-stencil} and \eqref{eq:lcbc2-stab-ghosts}
gives
\begin{align*}
(W_N)_{11}&=32, &
(W_N)_{22}&=2+4\theta,\\
(W_N)_{jj}&=4\theta \quad (3\le j\le N-2), &
(W_N)_{N-1,N-1}&=14+4\theta,\\
(W_N)_{12}&=-8+\theta, &
(W_N)_{N-2,N-1}&=-\theta,\\
(W_N)_{j,j+3}&=-2\theta \quad (1\le j\le N-4).
\end{align*}
The remaining entries are zero or determined by symmetry.
With $\edit{\mu_j}=(H_N)_{jj}$ and $\edit{\nu_j}=(H_N)_{j,j+1}$, the first and
second off-diagonal entries cancel away from the boundary
modifications because
\[
2(\edit{\mu_{j+1}}-\edit{\mu_j})+\edit{\nu_{j-1}}-\edit{\nu_{j+1}}=0,
\qquad
\edit{\mu_j}-\edit{\mu_{j+2}}+2(\edit{\nu_{j+1}}-\edit{\nu_j})=0.
\]
At the two ends, the closures give
$(W_N)_{11}=6\edit{\mu_1}+4\edit{\nu_1}$ and
$(W_N)_{N-1,N-1}=2\edit{\mu_{N-1}}-4\edit{\nu_{N-2}}$.

Expanding the squared differences in
\eqref{eq:lcbc2-stab-dissipation} gives the third off-diagonal
entries and their associated diagonal contributions. The terms
at $j=0$ and $j=N-3$ contribute $2\theta|w_3|^2$ and
$2\theta|w_{N-3}|^2$, respectively. Adding the two boundary
forms recovers the entries listed above, with all contributions
added when their indices coincide.

For $N=3$, direct substitution of the ghost values gives
\[
D_N=\begin{pmatrix}3&-3\\2&1\end{pmatrix},
\qquad
H_N=\begin{pmatrix}6&-1\\-1&7\end{pmatrix}.
\]
Multiplying these matrices yields
\eqref{eq:lcbc2-stab-dissipation-smallest}.
\end{proof}

\begin{lemma}[Nonnegative dissipation]
\label{lem:lcbc2-nonnegative-dissipation}
For every $N\ge3$, the matrix $W_N$ is positive semidefinite.
\end{lemma}

\begin{proof}
Since $0<\theta\le1$, the matrices $B_L$ and $B_R$ have positive
leading diagonal entries and satisfy
\[
\det B_L=\theta(76-5\theta)>0,
\qquad
\det B_R=\theta(28+3\theta)>0.
\]
They are therefore positive definite. For $N\ge 4$, each term on
the right-hand side of \eqref{eq:lcbc2-stab-dissipation} is
nonnegative. For $N=3$, \eqref{eq:lcbc2-stab-dissipation-smallest}
expresses $W_N$ as the sum of the two positive definite matrices.
Hence $\mathbf w^*W_N\mathbf w\ge0$ for every
$\mathbf w\in\mathbb C^{N-1}$.
\end{proof}

\begin{proof}[Proof of Theorem~\ref{thm:lcbc2-uniform-stability}]
Since $H_N$ is independent of time, differentiation of
$\edit{\mathcal E}(s)=\mathbf v(s)^*H_N\mathbf v(s)$ along the solution
of~\eqref{eq:lcbc2-stab-scaled} gives
\[
\frac{\mathrm d\edit{\mathcal E}}{\mathrm ds}
=-\mathbf v(s)^*W_N\mathbf v(s)\le0,
\]
where the inequality follows from
Lemma~\ref{lem:lcbc2-nonnegative-dissipation}. Applying
Lemma~\ref{lem:lcbc2-stab-H-bounds} at times $s$ and $0$ yields
\[
4\|\mathbf v(s)\|_2^2
\le \edit{\mathcal E}(s)\le \edit{\mathcal E}(0)
\le 8\|\mathbf u^0\|_2^2.
\]
Since $\mathbf v(s)=e^{tL_N}\mathbf u^0$ with $s=t/(2h^3)$,
we obtain
\[
\|e^{tL_N}\mathbf u^0\|_2
\le\sqrt{2}\,\|\mathbf u^0\|_2
\qquad (t\ge0,\ N\ge3).
\]
Taking the supremum over all nonzero initial vectors
$\mathbf u^0$ proves~\eqref{eq:lcbc2-stab-bound}.
\end{proof}

\section{Time integration}
\label{sec:time-integration}
We integrate the semi-discrete system~\eqref{eq:semidiscrete}
using the explicit third-order Adams--Bashforth method (AB3), whose stability region, unlike those of forward Euler and AB2, contains a segment of the imaginary axis.
Let $t^n=n\Delta t$ and let $\mathbf U^n$ denote the vector
of interior grid values at time $t^n$. For each spatial order
$p\in\{2,4,6\}$, let $\mathbf F^n$ denote the right-hand side
of~\eqref{eq:semidiscrete} evaluated at $t=t^n$ with interior
values $\mathbf U^n$; the boundary values and the ghost values
are given at $t^n$ by~\eqref{eq:semidiscrete} and the LCBC
closures of Section~\ref{sec:lcbc}.

Starting from the sampled initial data $\mathbf U^0$, we take
one forward Euler step followed by one second-order
Adams--Bashforth step,
\begin{equation}\label{eq:lcbc-time-startup}
\mathbf U^1=\mathbf U^0+\Delta t\,\mathbf F^0,
\qquad
\mathbf U^2=\mathbf U^1+\frac{\Delta t}{2}
\left(3\mathbf F^1-\mathbf F^0\right).
\end{equation}
For $n\ge2$, the AB3 update is
\begin{equation}\label{eq:lcbc-ab3}
\mathbf U^{n+1}
=\mathbf U^n+\frac{\Delta t}{12}
\left(23\mathbf F^n-16\mathbf F^{n-1}+5\mathbf F^{n-2}\right).
\end{equation}
Since $\mathbf F^{n-1}$ and $\mathbf F^{n-2}$ are stored, each step
requires one new evaluation of $\mathbf F^n$, including its ghost values.

We choose the time step using a linear stability analysis of the interior scheme. This analysis is dominated by the dispersive term, whose eigenvalues scale like $h^{-3}$, compared with $h^{-1}$ for the advective term. Applying the centered stencil~\eqref{eq:Doperators} to the Fourier mode $e^{\mathrm{i}j\vartheta}$, $\vartheta\in[-\pi,\pi]$, gives
\begin{equation}\label{eq:sigma-p}
D_3^{(p)}e^{\mathrm{i}j\vartheta}=-\frac{\mathrm{i}\,\sigma_p(\vartheta)}{h^3}\,e^{\mathrm{i}j\vartheta},
\qquad
\sigma_p(\vartheta)=-\frac{2}{\delta_3}\sum_{i=1}^{p/2+1}\beta_i\sin(i\vartheta),
\end{equation}
with $\beta_i$ and $\delta_3$ from Table~\ref{tab:stencils}. Since $\sigma_p$ is real, the eigenvalues $\lambda=\mathrm{i}\sigma_p(\vartheta)/h^3$ of $-D_3^{(p)}$ are pure imaginary, and AB3 is stable for such eigenvalues when $\Delta t\,|\lambda|\le y_*$, with $y_*\approx0.7236$. Imposing this condition for all $\vartheta$ gives
\begin{equation}\label{eq:lcbc-ab3-step-scale}
\Delta t \le C_p h^3,
\qquad
C_p=\frac{y_*}{\max_\vartheta|\sigma_p(\vartheta)|},
\end{equation}
with $C_2\approx0.279$, $C_4\approx0.157$, and $C_6\approx0.117$. In the numerical experiments, we use $\Delta t=Ch^3$ with $C<C_p$; the values of $C$ are given in Section~\ref{sec:numerics}.

For smooth solutions, the AB3 recurrence has a formal
$O(\Delta t^3)$ error, and the forward Euler starting step
contributes $O(\Delta t^2)$. With $\Delta t=Ch^3$, the temporal
error is therefore $O(h^6)$, no larger than the spatial error
for $p=2,4,6$.

\edit{The LCBC closures determine the ghost values in space, so they can be
combined with any time integrator. We use AB3 in the numerical
experiments because it is simple to implement, requires one evaluation of
the right-hand side per step, and keeps the temporal error no larger than
the spatial error. Other time-stepping methods can be applied to the
semi-discrete system~\eqref{eq:semidiscrete} with the same closures. In
particular, the restriction $\Delta t=O(h^3)$ comes from the explicit
treatment of the dispersive term. An implicit--explicit (IMEX) scheme that
treats the dispersive term implicitly and the nonlinear term explicitly
would avoid this restriction, typically leaving the milder condition
$\Delta t=O(h)$ associated with the advective term. The closures would then
modify only a few rows of the implicit system near each boundary, and for
$p=6$ the nonlinear CBC~\eqref{eq:cbcL2} could be handled by lagging or by
fixed-point iteration within each step.}

\section{Numerical results}
\label{sec:numerics}
In this section, we assess the accuracy and stability of the fully discrete KdV schemes with second-, fourth-, and sixth-order LCBC closures. We first verify the convergence rates using a manufactured solution and then consider two classical benchmarks involving the propagation of a single solitary wave and the collision of two solitons. For the two-soliton benchmark, we also compare the accuracy and
stability of the sixth-order LCBC closures with those of a polynomial extrapolation closure of the same formal order. We next test numerically whether the fourth- and sixth-order schemes, linearized about zero, are uniformly stable, as proved for the second-order scheme in Section~\ref{sec:lcbc2-uniform-stability}. Finally, we consider a Riemann problem that produces a dispersive shock wave (DSW) and a slowly varying time-dependent boundary condition that generates a train of solitary waves.

\subsection{Convergence of the fully discrete schemes}
In this subsection, we verify the convergence rates of the fully discrete KdV schemes with second-, fourth-, and sixth-order LCBC closures. We first use a manufactured solution and then consider two classical benchmarks involving the propagation of a single solitary wave and the collision of two solitons. All three tests are performed on the unit interval $[0,1]$.

For each test, the initial and boundary
data and the time derivatives required by the boundary closures are
obtained from the exact solution. The forcing term and its required
derivatives are evaluated analytically for the manufactured solution
and vanish for the two soliton benchmarks.

For each test, we measure the error at its final time $T$ by
\begin{equation*}
    e_N = \max_{1 \le j \le N-1}
    \left|u_j(T)-u^e(x_j,T)\right|,
\end{equation*}
where $u_j(T)$ is the numerical solution at the interior node
$x_j=jh$, with $h=1/N$. The observed convergence order
between successive grids is $\log_2(e_{N/2}/e_N)$. We use uniform grids with
$N=20,40,80,160$ intervals and set $\Delta t=Ch^3$, with $C=0.2,0.1,0.08$ for the second-, fourth-, and sixth-order spatial discretizations, respectively.
\subsubsection{Manufactured solution}
We first verify the accuracy of the fully discrete schemes for the KdV
equation with the LCBC method using the manufactured solutions approach. We select a traveling profile of the form
\begin{equation}
    u^e(x,t)=1+\sin(5x-70t+0.5),
\end{equation}
and set $f=u_t^e+6u^eu_x^e+u_{xxx}^e$ so that $u^e$ satisfies
the forced KdV equation. The boundary data vary in time at both endpoints, so their time
derivatives contribute to the ghost-point formulas wherever required. The final time is $T=0.1$, \edit{by which the boundary data have completed
slightly more than one period and the profile has traveled $1.4$ times the
length of the domain.}

\begin{figure}[htbp!]
  \centering
  \includegraphics[width=0.6\textwidth]{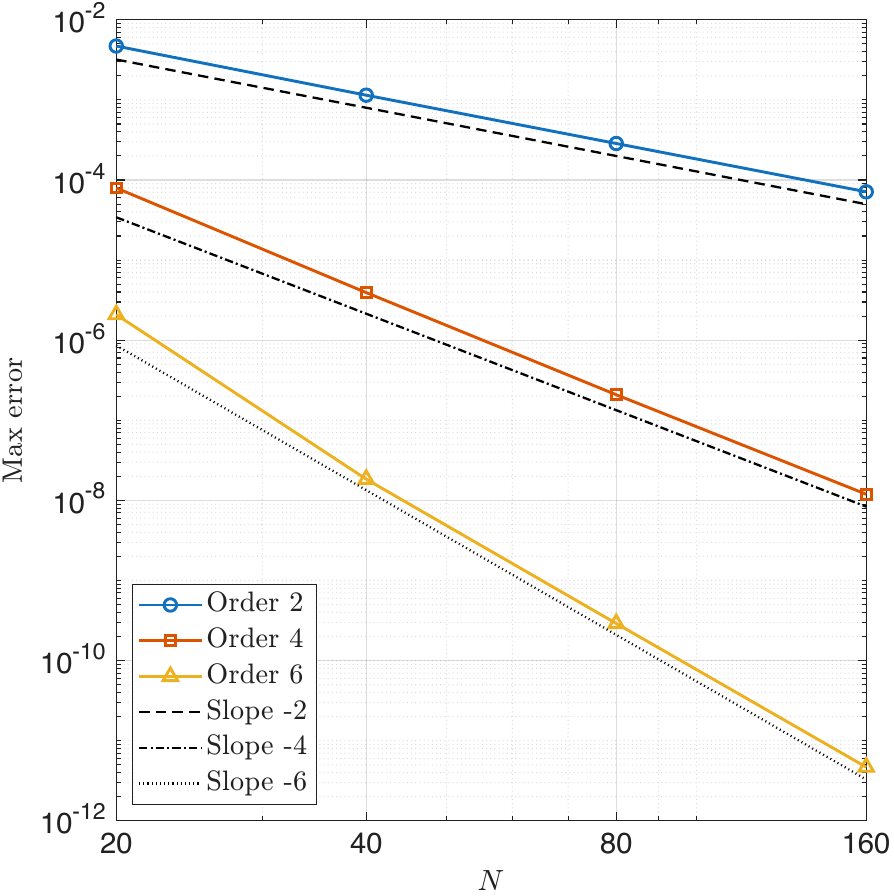}
  \caption{Manufactured solution: Maximum error at the final time against $N$.}
    \label{fig:mms-convergence}
\end{figure}

%Table~\ref{tab:mms-convergence} and 
Figure~\ref{fig:mms-convergence} shows the maximum errors at $T=0.1$
as a function of the number of grid intervals $N$. Calculations are performed using schemes with order of accuracy 2, 4 and 6. In each case, the computed errors can be compared with reference lines indicating the design order of accuracy. We observe that the computed errors show the expected convergence rates.
%\begin{table}[htbp]
% \centering
% \begin{tabular}{@{}r rr rr rr@{}}
% \toprule
% & \multicolumn{2}{c}{Second order}
% & \multicolumn{2}{c}{Fourth order}
% & \multicolumn{2}{c}{Sixth order} \\
% & \multicolumn{2}{c}{$\Delta t=0.20\,\Delta x^3$}
% & \multicolumn{2}{c}{$\Delta t=0.10\,\Delta x^3$}
% & \multicolumn{2}{c}{$\Delta t=0.08\,\Delta x^3$} \\
% \cmidrule(lr){2-3}\cmidrule(lr){4-5}\cmidrule(l){6-7}
% $N$ & $e_N$ & Rate & $e_N$ & Rate & $e_N$ & Rate \\
% \midrule
%  20 & $4.703\times10^{-3}$ & --   & $7.952\times10^{-5}$ & --   & $2.088\times10^{-6}$  & --   \\
%  40 & $1.145\times10^{-3}$ & 2.04 & $3.930\times10^{-6}$ & 4.34 & $1.841\times10^{-8}$  & 6.83 \\
%  80 & $2.855\times10^{-4}$ & 2.00 & $2.086\times10^{-7}$ & 4.24 & $2.910\times10^{-10}$ & 5.98 \\
% 160 & $7.124\times10^{-5}$ & 2.00 & $1.195\times10^{-8}$ & 4.13 & $4.684\times10^{-12}$ & 5.96 \\
% \bottomrule
% \end{tabular}
% \caption{Final-time errors and observed convergence rates for the
% manufactured solution at $T=0.1$.}
% \label{tab:mms-convergence}
% \end{table}
\subsubsection{Single soliton}
We next test the boundary closures by propagating a solitary wave
through the computational domain. We set $f=0$ and use the exact
traveling-wave solution of the KdV equation~\cite{MARCHANT2004}
\begin{equation}
    u^e(x,t)=\frac{c}{2}\,
    \operatorname{sech}^2\!\left(\frac{\sqrt{c}}{2}(x-ct-x_c)\right),
\end{equation}
with $c=36$, $x_c=-0.4$, and $T=0.06$. The crest starts to the
left of the domain, enters through $x=0$ at $t\approx0.0111$,
and exits through $x=1$ at $t\approx0.0389$. The simulation thus
tests the boundary closures as the wave passes through both endpoints.

\begin{figure}[htbp!]
  \centering
  \includegraphics[width=0.6\textwidth]{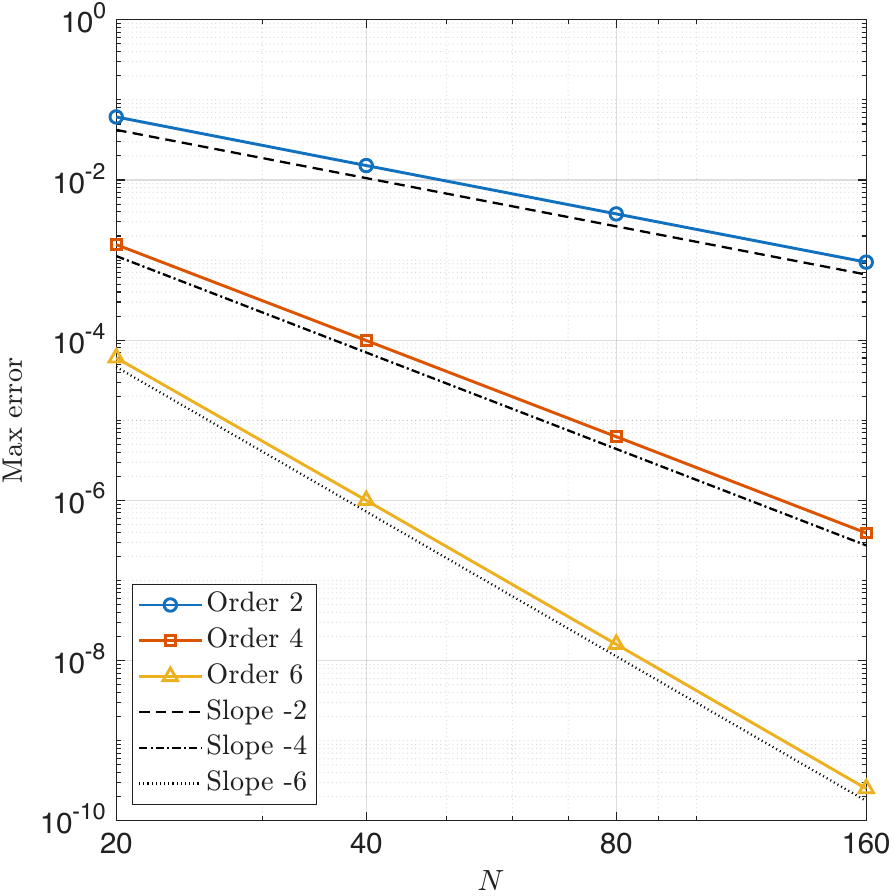}
  \caption{Single soliton: Maximum error at the final time against $N$.}
    \label{fig:soliton-convergence}
\end{figure}

Figure~\ref{fig:soliton-convergence} shows the maximum errors at
$T=0.06$, after the soliton crest has passed through both endpoints. We observe
that the computed errors agree with the expected convergence rates.

\subsubsection{Two-soliton collision}
To address a more complex case, we use Hirota's exact two-soliton solution~\cite{Hirota1971}
of the KdV equation (with $f=0$), given by
\begin{equation}
    u^e(x,t)=2\,\partial_x^2\log\tau(x,t), \qquad
    \tau=1+e^{\edit{\eta_1}}+e^{\edit{\eta_2}}
        +\left(\frac{k_1-k_2}{k_1+k_2}\right)^2
         e^{\edit{\eta_1}+\edit{\eta_2}},
\end{equation}
where $\edit{\eta_i}=k_i(x-\edit{s_i})-k_i^3t$ for $i=1,2$ with $k_1=8$, $k_2=4$, $\edit{s_1}=-0.407$, $\edit{s_2}=0.029$ and final time $T=0.028$. 

\begin{figure}[htbp!]
  \centering
  \includegraphics[width=0.7\textwidth]{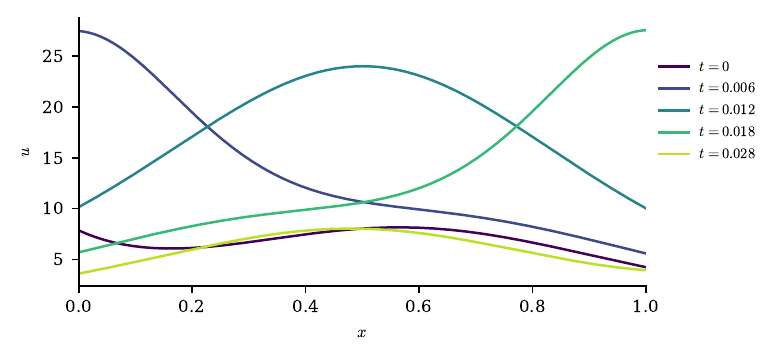}
  \caption{Two-soliton solution on $[0,1]$ at five times.}
  \label{fig:twosoliton}
\end{figure}

The fast and slow solitons have asymptotic amplitudes $32$ and $8$
and speeds $64$ and $16$, respectively. Figure~\ref{fig:twosoliton} shows the evolution. At $t=0$, their crests are near $x=-0.40$ and $x=0.56$, respectively. The fast crest enters through $x=0$ at $t\approx0.006$. During the interaction, the profile
forms a single hump of height approximately $24$ near $x=0.5$ at
$t\approx0.012$. The fast crest exits through $x=1$ at
$t\approx0.018$, while the slower soliton re-emerges behind it with
a backward phase shift. At $T=0.028$, the slow crest is near
$x=0.48$. The passage of the fast soliton through both endpoints produces
strongly time-dependent boundary data.

\begin{figure}[htbp!]
  \centering
  \includegraphics[width=0.6\textwidth]{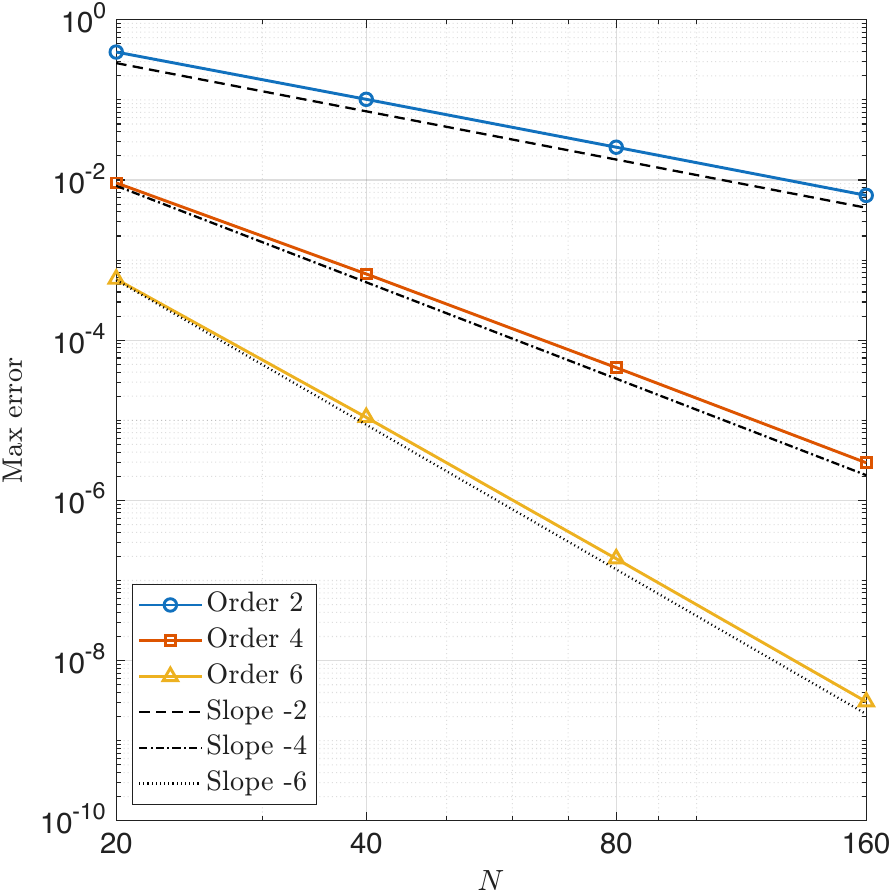}
  \caption{Two-soliton solution: Maximum error at the final time against $N$.}
    \label{fig:twosoliton-convergence}
\end{figure}

Figure~\ref{fig:twosoliton-convergence} shows the maximum errors at $T=0.028$, after the interaction and the exit of the faster soliton. Comparing the computed errors with the reference lines, we again observe the expected rate of convergence of the
fully discrete schemes.

\subsubsection{Comparison with polynomial extrapolation}
\label{sec:extrapolation}
We use the two-soliton problem to compare LCBC with polynomial extrapolation. For
extrapolation, we keep the sixth-order interior scheme and compute the
ghost values from polynomials of the same degree, six, determined by the
boundary data and interior values alone,
\begin{equation}\label{eq:extrapolation}
\begin{aligned}
  &P_{\mathrm L}(0)=g_0, &&P_{\mathrm L}(x_j)=u_j, &&j=1,\dots,6,\\
  &P_{\mathrm R}(1)=g_1,\quad P_{\mathrm R}'(1)=g_2, &&P_{\mathrm R}(x_{N-j})=u_{N-j}, &&j=1,\dots,5.
\end{aligned}
\end{equation}
The ghost values obtained by extrapolation are accurate to $O(h^7)$, the
same order as those of LCBC, so the two closures have the same formal
accuracy. The fast soliton crosses both boundaries before the final time, so we measure the largest
error over the whole run,
\begin{equation*}
  \edit{e_N^{\max}}=\max_{0<t_n\le T}\ \max_{1\le j\le N-1}\left|u_j^n-u^e(x_j,t_n)\right|,
\end{equation*}
evaluated at up to $2000$ equally spaced time levels.

\begin{table}[!htbp]\centering\small
  \caption{Two-soliton problem, sixth-order scheme: largest error $\edit{e_N^{\max}}$ over
  space and time with LCBC and with the
  extrapolation~\eqref{eq:extrapolation}, for $\Delta t=0.08h^3$.}
  \label{tab:extrapolation}
  \begin{tabular}{@{}r cc cc@{}}
    \toprule
    & \multicolumn{2}{c}{LCBC} & \multicolumn{2}{c}{Extrapolation}\\
    \cmidrule(lr){2-3}\cmidrule(l){4-5}
    $N$ & $\edit{e_N^{\max}}$ & rate & $\edit{e_N^{\max}}$ & rate\\
    \midrule
    20 & $3.2\times10^{-3}$ & -- & $6.0\times10^{-3}$ & -- \\
    40 & $4.5\times10^{-5}$ & 6.16 & $1.4\times10^{-4}$ & 5.39 \\
    80 & $6.8\times10^{-7}$ & 6.06 & $2.8\times10^{-6}$ & 5.67 \\
    160 & $1.1\times10^{-8}$ & 5.97 & $4.8\times10^{-8}$ & 5.86 \\
    \bottomrule
  \end{tabular}
\end{table}

\begin{figure}[!htbp]
\centering
  \includegraphics[width=\textwidth]{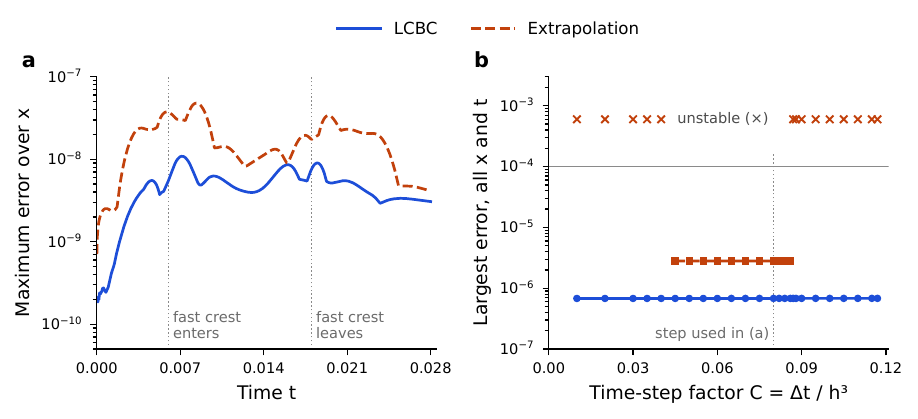}
  \caption{Two-soliton problem, sixth-order scheme with LCBC and with
  the extrapolation~\eqref{eq:extrapolation}. (a) Maximum error over $x$ against time for $N=160$
  and $\Delta t=0.08h^3$. Dotted lines mark the times at which the fast
  crest crosses $x=0$ and $x=1$. (b) Largest error $\edit{e_N^{\max}}$ for $N=80$ against the
  time-step factor $C=\Delta t/h^3$, up to the AB3 limit of the interior
  scheme, $C\approx0.1173$. Crosses mark unstable runs
  (error above $1$); their height has no meaning.}
  \label{fig:extrapolation}
\end{figure}

With $\Delta t=0.08h^3$, both closures give stable computations, and the
observed rates approach six (Table~\ref{tab:extrapolation}). On the
finest grid, the largest error with LCBC is $4.4$ times smaller than
with extrapolation. Figure~\ref{fig:extrapolation}(a) shows
that the errors with extrapolation peak shortly after the fast crest
crosses each boundary.

The closures also differ in stability. For $N=80$, LCBC is stable for
every time step tested up to $C=0.117$, essentially the AB3 limit of the
interior scheme, $C\approx0.1173$, whereas extrapolation is stable only
for $0.045\le C\le0.086$ (Figure~\ref{fig:extrapolation}(b)). Moreover,
linearized about zero, the semi-discrete operator with extrapolation has
eigenvalues with positive real part, the largest increasing like $N^2$
from $4.2\times10^3$ at $N=40$ to $3.6\times10^5$ at $N=320$. Its
stability within this window therefore relies on the damping of the AB3
scheme. With LCBC, all eigenvalues have real part at most $-75.8$ on the
same grids. At this degree, replacing interior values by compatibility
conditions improves both the accuracy and the stability of the closure.

\subsection{Linear stability of the fourth- and sixth-order schemes}
\label{sec:num-stability}
Theorem~\ref{thm:lcbc2-uniform-stability} establishes that the second-order
scheme for the linearized problem is uniformly stable, i.e.~the solution can
grow by at most a fixed factor, however fine the grid. For the fourth-
and sixth-order schemes we test this property numerically. For each of
several grids, we bound the largest growth of the solution from above
with a weighted energy that cannot increase in time, as was done
analytically for the second-order scheme in
Section~\ref{sec:lcbc2-uniform-stability}, and check this bound against
the growth computed directly.

We begin by writing the semi-discrete schemes for the linearized
problem in matrix form. For $p=2,4,6$, let $D_N^{(p)}\in\mathbb R^{(N-1)\times (N-1)}$ be the
matrix of the operator $\delta_3h^3D_3^{(p)}$ in~\eqref{eq:Doperators},
\[
  (D_N^{(p)}\mathbf w)_j=\sum_{i=1}^{p/2+1}\beta_i\,(w_{j+i}-w_{j-i}),
  \qquad 1\le j\le N-1,
\]
with $w_0=w_N=0$ and the ghost values given by the LCBC closures of
Sections~\ref{sec:lcbc2}--\ref{sec:lcbc6} with zero data. The
semi-discretization of~\eqref{eq:lcbc-stab-linear} is
\begin{equation}\label{eq:numstab-ode}
  \frac{\mathrm d\mathbf u}{\mathrm dt}=L_N\mathbf u,\qquad
  L_N=-\frac{1}{\delta_3h^3}\,D_N^{(p)},
\end{equation}
which for $p=2$ is~\eqref{eq:lcbc2-stab-ode}. The scheme is uniformly
stable if
\begin{equation}\label{eq:numstab-KN}
  K_N=\sup_{t\ge0}\bigl\|e^{tL_N}\bigr\|_2
\end{equation}
is bounded independently of $N$.

To bound $K_N$ from above, we use an energy matrix, as in
Theorem~\ref{thm:lcbc2-uniform-stability}. If $H$ is
symmetric with
\begin{equation}\label{eq:numstab-cert}
  \kappa_{\min}I\preceq H\preceq\kappa_{\max}I,\qquad
  H D_N^{(p)}+(D_N^{(p)})^{\mathsf T}H\succeq0,
\end{equation}
then the energy $\mathbf u^*H\mathbf u$ is nonincreasing along the
solutions of~\eqref{eq:numstab-ode}, and
$\|e^{tL_N}\|_2\le\sqrt{\kappa_{\max}/\kappa_{\min}}$ for all $t\ge0$. Following the
tridiagonal weight~\eqref{eq:lcbc2-stab-H}, we seek $H$ with bandwidth
$p/2$: tridiagonal for $p=2$, pentadiagonal for $p=4$, and heptadiagonal
for $p=6$. For each $N$, we 
\edit{use semidefinite programming to compute a banded matrix $H$ for which
$\kappa_{\max}/\kappa_{\min}$ is close to the smallest possible value,} and verify
both conditions in~\eqref{eq:numstab-cert} in exact arithmetic. The
resulting values of $\sqrt{\kappa_{\max}/\kappa_{\min}}$, listed in Table~\ref{tab:numstab-KN},
are below $1.09$ for every order and do not grow with $N$.

To check how sharp the upper bound $\sqrt{\kappa_{\max}/\kappa_{\min}}$ is, we also compute
$\|e^{tL_N}\|_2$ directly. We evaluate the norm at $200$ equally spaced
times in $0\le t\le 2h^3$, where the closures produce their growth, and
at $400$ equally spaced times in $2h^3\le t\le h^2$, the time grid-scale
waves need to cross the domain. We then refine the largest sampled
value by a local search between the two neighbouring samples. Since
$K_N$ is the
largest growth over all times, the largest value found, which we denote
by $\tilde K_N$, satisfies $\tilde K_N\le K_N\le\sqrt{\kappa_{\max}/\kappa_{\min}}$.

\begin{table}[H]
  \centering\small
  \caption{Uniform stability of the linearized schemes
  \eqref{eq:numstab-ode}: the computed peak $\tilde K_N$ (a lower bound for $K_N$) and
  the bound $\sqrt{\kappa_{\max}/\kappa_{\min}}$ from an energy matrix of
  bandwidth $p/2$ (an upper bound). For $p=2$,
  Theorem~\ref{thm:lcbc2-uniform-stability} gives $K_N\le\sqrt2$ for
  every $N$.}
  \label{tab:numstab-KN}
  \begin{tabular}{@{}r cc cc cc@{}}
    \toprule
    & \multicolumn{2}{c}{$p=2$} & \multicolumn{2}{c}{$p=4$} & \multicolumn{2}{c}{$p=6$}\\
    \cmidrule(lr){2-3}\cmidrule(lr){4-5}\cmidrule(l){6-7}
    $N$ & $\tilde K_N$ & $\sqrt{\kappa_{\max}/\kappa_{\min}}$ & $\tilde K_N$ & $\sqrt{\kappa_{\max}/\kappa_{\min}}$ & $\tilde K_N$ & $\sqrt{\kappa_{\max}/\kappa_{\min}}$\\
    \midrule
    25  & 1.01047 & 1.0613 & 1.00602 & 1.0410 & 1.04479 & 1.0871\\
    50  & 1.01083 & 1.0644 & 1.00602 & 1.0416 & 1.04645 & 1.0889\\
    100 & 1.01098 & 1.0652 & 1.00602 & 1.0416 & 1.04739 & 1.0888\\
    200 & 1.01105 & 1.0652 & 1.00602 & 1.0413 & 1.04792 & 1.0888\\
    400 & 1.01107 & 1.0651 & 1.00602 & 1.0414 & 1.04817 & 1.0888\\
    800 & 1.01108 & 1.0651 & 1.00602 & 1.0414 & 1.04829 & 1.0887\\
    \bottomrule
  \end{tabular}
\end{table}

Table~\ref{tab:numstab-KN} shows that the fourth- and sixth-order
schemes are uniformly stable on the grids tested, like the second-order
scheme. For every order, the two bounds determine $K_N$ to within
$0.06$, and neither changes \edit{significantly} with $N$.

This analysis concerns the linearized problem with zero boundary
values. It does not account for nonzero boundary values, the advection
added by the nonlinear term, or the time integration. The nonlinear
computations of Sections~\ref{sec:dsw} and~\ref{sec:ms}, which include
all three, remained stable throughout.

\subsection{Dispersive shock wave}
\label{sec:dsw}
In this test case, we assess the ability of the proposed scheme to resolve a dispersive
shock wave (DSW) generated by a downward step. The step evolves into
an expanding train of oscillations whose edges, envelopes, and local
wavelength are predicted by the Gurevich--Pitaevskii modulation
solution~\cite{GurevichPitaevskii1973,EL2016}. We compare the numerical
solution with these predictions and assess its convergence on nested
grids.

Following Barthwal et al.~\cite{BDR26}, we solve
\begin{equation}
    u_t+uu_x+\gamma u_{xxx}=0,
    \qquad -8<x<2,\quad 0<t\le 3,
    \qquad \gamma=10^{-4},
    \label{eq:dsw-problem}
\end{equation}
with the smoothed step
\begin{equation*}
    u(x,0)=\frac12\left(1-\tanh\frac{x}{\omega}\right),
    \qquad \omega=10^{-3}.
\end{equation*}
The boundary conditions represent the constant far-field states:
\begin{equation*}
    u(-8,t)=1,\qquad u(2,t)=0,\qquad u_x(2,t)=0.
\end{equation*}
We map the problem to the unit interval and normalize the equation
to apply the solver. In the original variables, the nominal
AB3 time step is $\Delta t=Ch^3/\gamma$, where
$h=10/N$ and $C=0.1$ and $0.08$ for the fourth- and
sixth-order schemes, respectively. We report all results in the
original variables.

Let $\varepsilon=\sqrt{\gamma}=10^{-2}$. For large $t/\varepsilon$,
the modulation solution for the unit step describes the wave train
in $-1<x/t<2/3$ as a locally periodic wave,
\begin{equation}
    u \approx 2\,\operatorname{dn}^2(\xi\mid m)-(1-m),
    \label{eq:gp}
\end{equation}
where $\xi$ is the local phase variable. With $m$ held fixed locally,
$\xi=(x-Vt)/(\sqrt{6}\,\varepsilon)$ up to a constant phase shift,
with phase speed $V=(1+m)/3$. The elliptic parameter $m$ varies
with $z=x/t$ and is determined by
\begin{equation}
    z=\frac{1+m}{3}
      -\frac{2}{3}
       \frac{m(1-m)K(m)}{E(m)-(1-m)K(m)}.
    \label{eq:gp-m}
\end{equation}
Here $\operatorname{dn}$ is the Jacobi elliptic function, and $K$
and $E$ are the complete elliptic integrals of the first and second
kinds.

The limits $m\to0$ and $m\to1$ give the trailing harmonic edge
$x_-(t)=-t$ and the leading soliton edge $x_+(t)=2t/3$,
respectively. The predicted width of the oscillatory region is
therefore $5t/3$. Since $\operatorname{dn}^2(\xi\mid m)$ ranges
from $1-m$ to $1$ and has period $2K(m)$ in $\xi$, the upper and
lower envelopes are $1+m(x/t)$ and $1-m(x/t)$, and the local
wavelength is
\[
    \edit{\Lambda}(x,t)=2\sqrt{6}\,\varepsilon K(m(x/t)).
\]
The upper envelope tends to $2$ at the leading edge, giving a
leading solitary wave of twice the step height.

\begin{figure}[htbp!]
    \centering
    \includegraphics[width=0.7\textwidth]{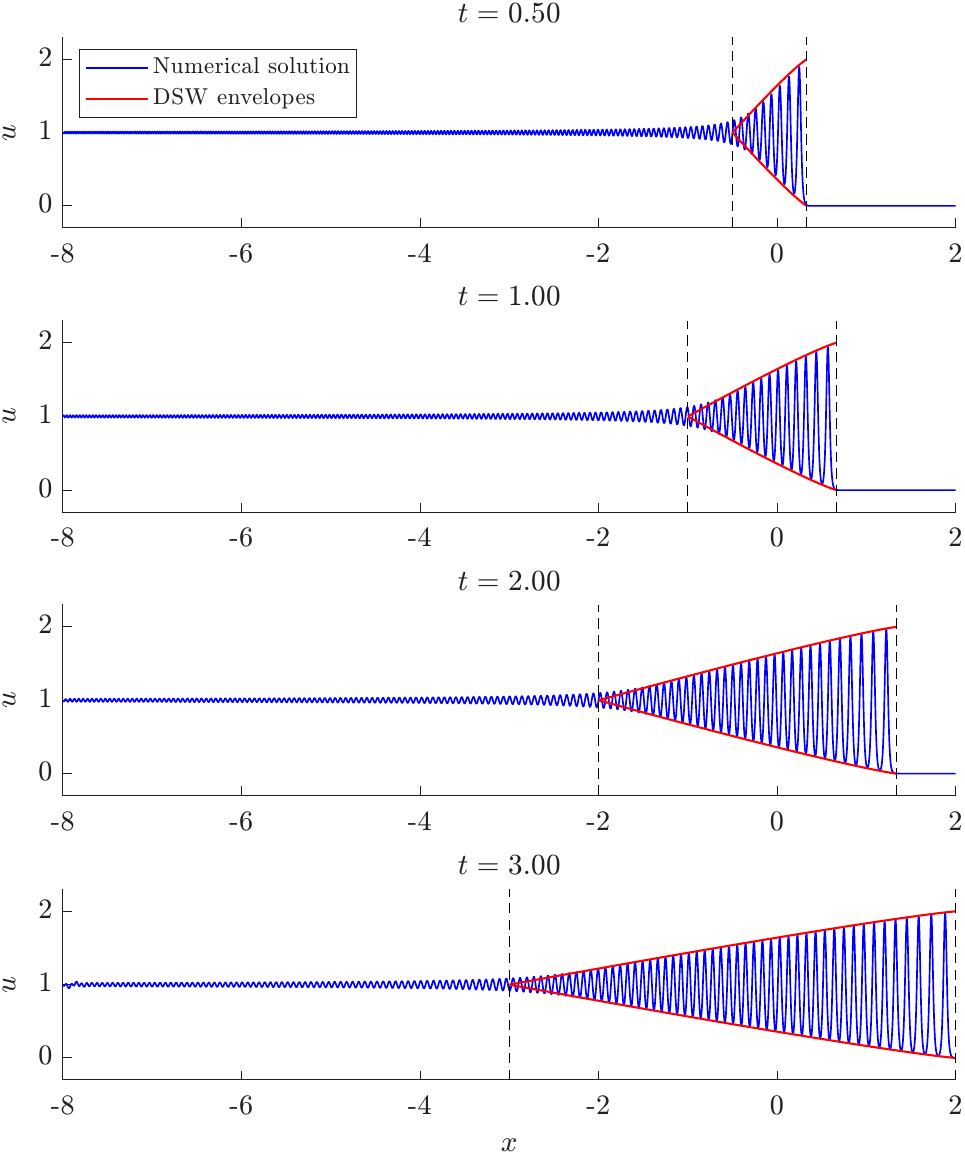}
    \caption{Fourth-order solution of \eqref{eq:dsw-problem} on
    $N=4000$ intervals at $t=0.5$, $1$, $2$, and $3$.
    The red curves show the modulation envelopes $1\pm m(x/t)$,
    and the dashed lines mark the predicted edges $x=-t$ and
    $x=2t/3$.}
    \label{fig:dsw-snap}
\end{figure}

\begin{figure}[htbp!]
    \centering
    \includegraphics[width=0.7\textwidth]{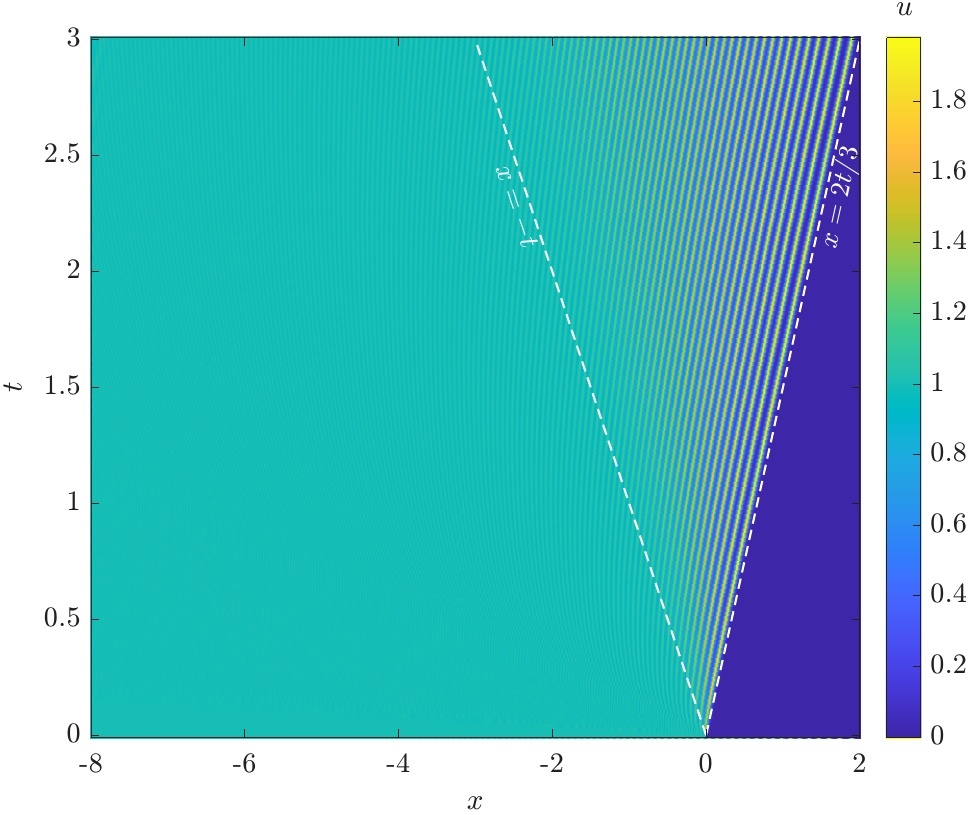}
    \caption{Space--time evolution of the fourth-order solution
    on $N=4000$ intervals. The dashed lines mark the predicted
    harmonic and soliton edges.}
    \label{fig:dsw-xt}
\end{figure}

Figures~\ref{fig:dsw-snap} and~\ref{fig:dsw-xt} show the fourth-order
solution on $N=4000$ intervals, for which
$h=2.5\times10^{-3}=\varepsilon/4$. The wave train expands
approximately along the predicted edge trajectories, and its crests
and troughs lie close to the modulation envelopes. 

\paragraph{Self-convergence}
We compare the fourth- and sixth-order solutions on nested grids
with $N=8000$, $16000$, and $32000$ subintervals at $t=1$, $2$, and $3$.
For each pair of grids, we evaluate the maximum difference at their
common nodes. Let $\edit{U_j^{(N)}}(t)$ denote the numerical solution at
$x_j=-8+10j/N$. We define
\begin{equation}\label{eq:self-conv}
\edit{\Delta_N}(t)=
\max_{0\le j\le N}
\bigl|\edit{U_j^{(N)}}(t)-\edit{U_{2j}^{(2N)}}(t)\bigr|,
\qquad
\edit{p_{\mathrm{obs}}}(t)=\log_2\!\left(\frac{\edit{\Delta_{8000}}(t)}{\edit{\Delta_{16000}}(t)}\right).
\end{equation}

\begin{table}[htbp!]
  \centering
  \small
  \caption{Self-convergence for the dispersive shock wave with
  $\omega=10^{-3}$. The differences $\edit{\Delta_{8000}}$ and $\edit{\Delta_{16000}}$ compare
  the $8000$--$16000$ and $16000$--$32000$ grid pairs, respectively.}
  \label{tab:dsw-self-convergence}
  \begin{tabular}{@{}ccrrr@{}}
    \toprule
    Order & $t$ & $\edit{\Delta_{8000}}$ & $\edit{\Delta_{16000}}$ & $\edit{p_{\mathrm{obs}}}$ \\
    \midrule
    4 & 1 & $1.0\times10^{-3}$ & $6.4\times10^{-5}$ & 3.99 \\
      & 2 & $3.0\times10^{-4}$ & $1.9\times10^{-5}$ & 3.99 \\
      & 3 & $2.1\times10^{-4}$ & $1.3\times10^{-5}$ & 3.99 \\
    \midrule
    6 & 1 & $1.4\times10^{-5}$ & $1.8\times10^{-7}$ & 6.22 \\
      & 2 & $1.7\times10^{-5}$ & $2.8\times10^{-7}$ & 5.95 \\
      & 3 & $2.0\times10^{-5}$ & $3.9\times10^{-7}$ & 5.71 \\
    \bottomrule
  \end{tabular}
\end{table}

The rates in Table~\ref{tab:dsw-self-convergence} are $3.99$ at all
three times for the fourth-order scheme and range from $5.71$ to $6.22$
for the sixth-order scheme, close to the design orders. On the finest
pair of grids, the sixth-order differences are between $34$ and $350$
times smaller than the fourth-order ones.

Grids this fine are needed because the initial transition
has width $\omega=10^{-3}$, which is smaller than the mesh spacing
$h=1.25\times10^{-3}$ at $N=8000$.

% On the coarser grids $N=2000$, $4000$,
% and $8000$, the sixth-order rates are only $5.28$, $3.64$, and $3.31$ at
% $t=1$, $2$, and $3$, respectively. To assess the effect of resolving the
% initial transition, we repeat the sixth-order test with
% $\omega=2\times10^{-2}$ on these same three grids. The
% resulting rates are $5.22$, $5.91$, and $6.01$. This comparison indicates
% that the resolution of the initial transition plays a substantial
% role in the observed sixth-order rates.

\subsection{Solitary waves generated by slowly varying boundary data}
\label{sec:ms}
To assess the accuracy of the proposed schemes with LCBC in capturing boundary-generated waves, we consider two KdV problems studied by Marchant and Smyth~\cite{MarchantSmyth1991}. In both problems, a slowly varying Dirichlet condition at the left boundary generates a train of solitary waves from zero initial data. Decreasing boundary data generate progressively smaller and slower waves, whereas increasing boundary data generate progressively larger and faster waves that overtake those generated earlier.
We solve
\begin{equation}\label{eq:ms-problem}
\begin{cases}
u_t+6uu_x+u_{xxx}=0,
    & 0<x<L,\quad 0<t\le T,\\
u(x,0)=0,
    & 0\le x\le L,\\
u(0,t)=G(t),\qquad u(L,t)=u_x(L,t)=0,
    & 0<t\le T,
\end{cases}
\qquad L=150.
\end{equation}
The left boundary data are
\begin{equation}\label{eq:ms-forcing}
G(t)=S(t/\edit{t_{\mathrm r}})
\begin{cases}
0.3(1+t/70)^{-1}, & \text{decreasing data},\\
0.15(1+t/40),    & \text{increasing data},
\end{cases}
\qquad \edit{t_{\mathrm r}}=0.1,
\end{equation}
where $S$ is the smooth step function
\begin{equation}\label{eq:ms-smooth-step}
S(\edit{\zeta})=
\begin{cases}
0, & \edit{\zeta}\le 0,\\[2pt]
\displaystyle
\frac{1}{1+\exp\!\left(\frac{1}{\edit{\zeta}}-\frac{1}{1-\edit{\zeta}}\right)},
    & 0<\edit{\zeta}<1,\\[8pt]
1, & \edit{\zeta}\ge 1.
\end{cases}
\end{equation}
The factor $S(t/\edit{t_{\mathrm r}})$ smoothly switches on the boundary forcing over
$0\le t\le\edit{t_{\mathrm r}}$. Since $S$ and all its derivatives vanish at $\edit{\zeta}=0$,
the left boundary data are compatible with the zero initial condition.
For $t\ge\edit{t_{\mathrm r}}$, the data coincide with those of Marchant and Smyth.
We take $T=70$ for the decreasing case and $T=80$ for the increasing
case.
% In the decreasing
% case, halving $\tau$ on the $N=1500$ grid with the sixth-order scheme
% changes the final crest heights by at most $6\times10^{-4}$ and shifts
% the crests by about $0.05$. In a separate domain-length comparison,
% doubling $L$ changes the computed solution on the original interval
% by less than $6\times10^{-7}$.

For the computation, we map the problem to the unit interval using
$x=L\widehat{x}$, $t=L^3\widehat{t}$, and
$u=L^{-2}\widehat{u}$. This scaling preserves the coefficients of
the KdV equation. We report the results in the variables of
\eqref{eq:ms-problem}. We use the fourth- and sixth-order schemes with AB3 time integration on grids with $N=750$, $1500$,
and $3000$ subintervals. The time step is $\Delta t=Ch^3$,
where $h=L/N$ and $C=0.10$ and $0.08$ for the fourth- and
sixth-order schemes, respectively.

For the decreasing case, the modulation theory of Marchant and
Smyth~\cite[Eq.~(3.9)]{MarchantSmyth1991} gives the approximate crest envelope
\begin{equation}\label{eq:ms-env}
A(x,t)=\frac{4\edit{A_0}+\edit{x/t_{\mathrm d}}}{2(1+\edit{t/t_{\mathrm d}})},
\qquad 0<x<4\edit{A_0}t,
\qquad \edit{A_0}=0.3,\quad \edit{t_{\mathrm d}=70}.
\end{equation}

\begin{figure}[!htbp]
  \centering
  \includegraphics[width=0.65\textwidth]{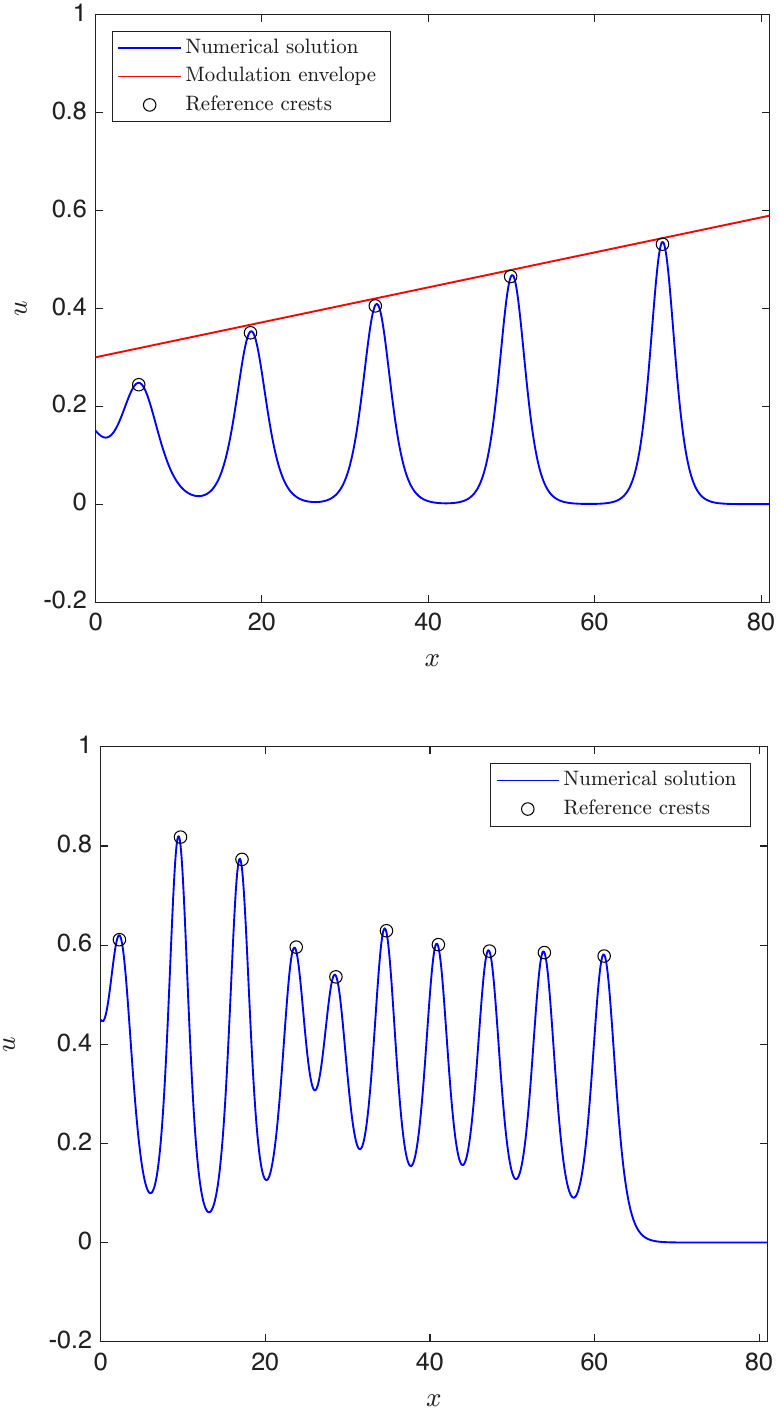}
  \caption{Numerical profiles obtained with the sixth-order scheme on the $N=1500$ grid. Top: decreasing boundary data at
  $t=70$, with the modulation-theory envelope~\eqref{eq:ms-env}.
  Bottom: increasing boundary data at $t=80$. Circles indicate
  crests digitized from~\cite{MarchantSmyth1991}.}
  \label{fig:ms-prof}
\end{figure}

\begin{figure}[!htbp]
  \centering
    \includegraphics[width=\textwidth]{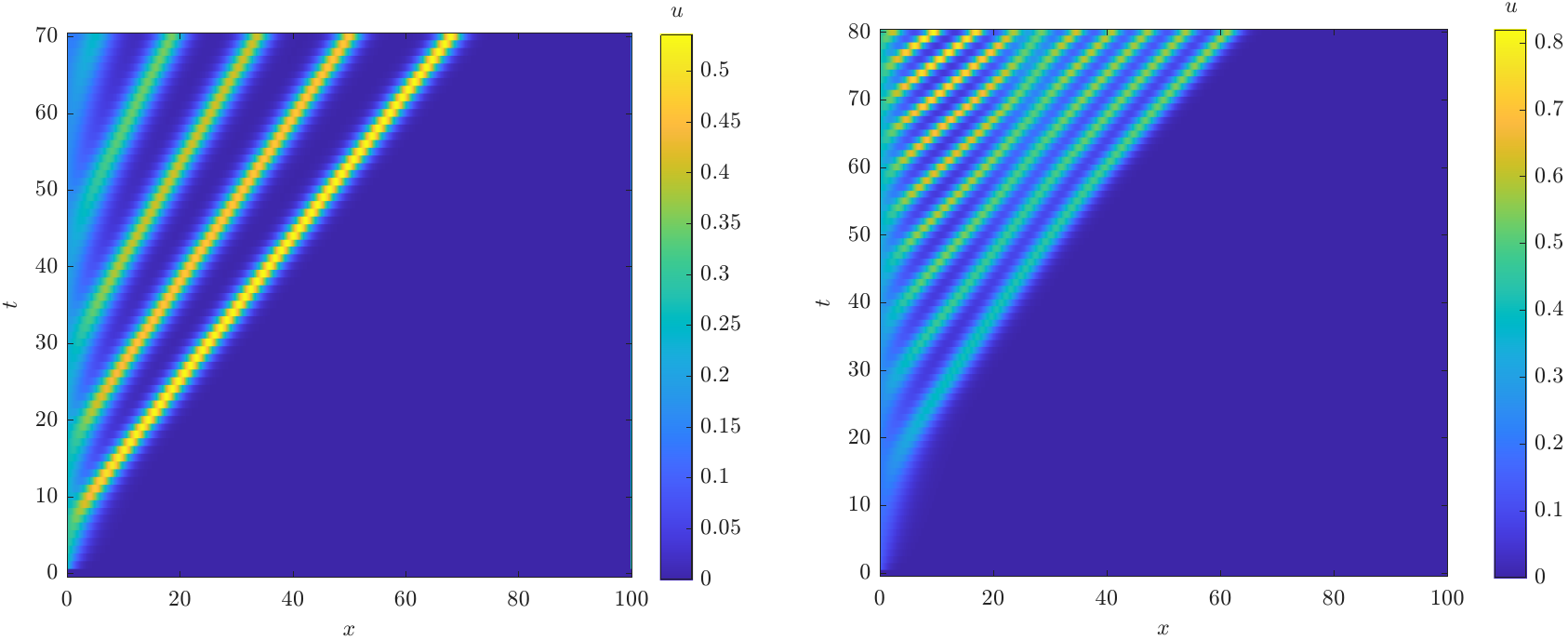}
  \caption{Space--time diagrams obtained with the sixth-order scheme on the $N=1500$ grid. Left: decreasing boundary data.
  Right: increasing boundary data. The right panel shows the
  overtaking interactions between successive solitary waves.}
  \label{fig:ms-xt}
\end{figure}

Figure~\ref{fig:ms-prof} shows the final profiles for the decreasing
and increasing boundary data at $t=70$ and $t=80$, respectively.
In both cases, the computed crest positions and heights agree closely
with those digitized from Marchant and
Smyth~\cite{MarchantSmyth1991}. For the decreasing data, the
modulation envelope~\eqref{eq:ms-env} captures the increase in crest
height from the trailing waves to the leading wave. It slightly
overestimates the heights of the fully formed solitary waves, with
a larger discrepancy for the wave still forming near the left
boundary. The space--time diagrams in Figure~\ref{fig:ms-xt} show
how the two wave trains develop. With decreasing boundary data,
waves generated later are smaller and travel more slowly, so the
spacing between successive crests increases. With increasing
boundary data, waves generated later are taller and travel faster,
allowing them to overtake the earlier waves.

We assess self-convergence with the differences $\edit{\Delta_N}(t)$
defined in~\eqref{eq:self-conv}, here with the rate
$\edit{p_{\mathrm{obs}}}(t)=\log_2\bigl(\edit{\Delta_{750}}(t)/\edit{\Delta_{1500}}(t)\bigr)$.
Table~\ref{tab:ms-convergence} reports the differences at the final
time for each case. Across all sampled times, the observed rates
range from $3.98$ to $4.07$ for the fourth-order scheme and from
$5.94$ to $6.09$ for the sixth-order scheme.

\begin{table}[!htbp]
  \centering
  \caption{Self-convergence at the final time for the decreasing
  and increasing boundary data.}
  \label{tab:ms-convergence}
  \begin{tabular}{@{}lcrrr@{}}
    \toprule
    Boundary data & Spatial order & $\edit{\Delta_{750}}$ & $\edit{\Delta_{1500}}$ & $\edit{p_{\mathrm{obs}}}$ \\
    \midrule
    Decreasing ($T=70$) & 4 & $2.6\times10^{-4}$ & $1.6\times10^{-5}$ & 4.03 \\
                        & 6 & $9.4\times10^{-6}$ & $1.5\times10^{-7}$ & 5.97 \\
    Increasing ($T=80$) & 4 & $4.7\times10^{-4}$ & $2.8\times10^{-5}$ & 4.04 \\
                        & 6 & $1.3\times10^{-5}$ & $2.1\times10^{-7}$ & 6.02 \\
    \bottomrule
  \end{tabular}
\end{table} 

\section{Conclusion}
\label{sec:conclusion}
We have developed LCBC closures of orders two, four, and six for
centered finite difference discretizations of the KdV equation on a
bounded interval. The closures keep the interior stencil up to the
boundary and compute the ghost values from local polynomials determined
by the boundary conditions, the CBCs, and interior values. Interior values
supply the information that the single boundary condition at the left
endpoint cannot, and the nonlinear CBCs of the sixth-order closure are
solved by a short fixed-point iteration.

For the schemes linearized about zero, we proved uniform
stability of the second-order scheme with a tridiagonal energy matrix,
and obtained energy estimates with grid-independent constants for the
fourth- and sixth-order schemes on all grids tested. With the third-order
Adams--Bashforth method, the schemes converged at their design orders for
a manufactured solution, a single soliton, and a two-soliton collision in
which the solitons cross the boundaries. Compared with polynomial
extrapolation of the same degree, the sixth-order LCBC closure gave
\edit{a smaller maximum error over the run} and remained stable for every time step tested up to the
stability limit of the interior scheme, whereas extrapolation was stable
only within a narrow range of time steps. The schemes also resolved a
dispersive shock wave in agreement with the Gurevich--Pitaevskii
modulation solution~\cite{GurevichPitaevskii1973,EL2016}, and reproduced the trains of solitary waves
generated by slowly varying boundary data computed by Marchant and Smyth~\cite{MarchantSmyth1991}.

It remains to be investigated whether the LCBC approach
applies to other nonlinear dispersive equations with different numbers
of boundary conditions at the two endpoints. Equations with higher-order
dispersion, such as the Kawahara equation~\cite{Kawahara1972}, need more ghost points and
higher-order CBCs, and equations with other nonlinearities, such as the
modified KdV~\cite{Miura1968} and Gardner
equations~\cite{MiuraGardnerKruskal1968}, lead to different nonlinear CBCs.
Another possible extension is to the Kadomtsev--Petviashvili~\cite{KadomtsevPetviashvili1970} and
Zakharov--Kuznetsov~\cite{ZakharovKuznetsov1974} equations in two space dimensions, where the
compatibility of the LCBC method with ghost-point codes on overlapping
grids could allow computations on curved and complex domains.

\appendix
\section{Energy matrix for the second-order scheme}
\label{app:lcbc2-construction-H}

We seek a real symmetric tridiagonal matrix $H_N$ for which the
modified energy $\mathbf v^*H_N\mathbf v$ is uniformly equivalent
to $\|\mathbf v\|_2^2$ and is nonincreasing along solutions of
\eqref{eq:lcbc2-stab-scaled}. Write $\edit{\mu_j}=(H_N)_{jj}$ and
$\edit{\nu_j}=(H_N)_{j,j+1}$. The energy derivative is determined by
$W_N=H_ND_N+D_N^{\mathsf T}H_N$. We choose the coefficients of
$H_N$ so that the quadratic form of $W_N$ splits into a sum of
squared differences and two nonnegative boundary forms.
The construction below uses $N\ge 5$. The smaller grids are
covered by the direct proof in
Section~\ref{sec:lcbc2-uniform-stability}.

\paragraph{Interior coefficients.}
Away from the boundary modifications, the stencil
\eqref{eq:lcbc2-stab-stencil} gives
\begin{align*}
(W_N)_{jj} &= 4(\edit{\nu_j}-\edit{\nu_{j-1}}),\\
(W_N)_{j,j+1} &= 2(\edit{\mu_{j+1}}-\edit{\mu_j})+\edit{\nu_{j-1}}-\edit{\nu_{j+1}},\\
(W_N)_{j,j+2} &= \edit{\mu_j}-\edit{\mu_{j+2}}+2(\edit{\nu_{j+1}}-\edit{\nu_j}),\\
(W_N)_{j,j+3} &= \edit{\nu_j}-\edit{\nu_{j+2}}.
\end{align*}
If $\edit{\nu_j}$ increases by a constant increment $\theta>0$, the
diagonal and third off-diagonal entries become $4\theta$ and
$-2\theta$, respectively. Taking the same increment for $\edit{\mu_j}$
cancels the first and second off-diagonal entries. The resulting
interior pattern is generated by
\[
2\theta\sum_{j=0}^{N-3}|w_{j+3}-w_j|^2,
\qquad w_0=w_{N}=0.
\]
We therefore seek weights of the form
\[
\edit{\mu_j}=\rho+(j-1)\theta,\qquad
\edit{\nu_j}=\edit{\nu_1}+(j-1)\theta,
\]
where $\rho=\edit{\mu_1}$.

\paragraph{Right boundary.}
The closure $w_{N+1}=w_{N-1}$ gives
\[
(W_N)_{N-2,N-1}
=2(\edit{\mu_{N-1}}-\edit{\mu_{N-2}})+\edit{\nu_{N-3}}+\edit{\nu_{N-2}}
=\theta+2\edit{\nu_{N-2}}.
\]
After subtracting the squared-difference contribution, the first
diagonal entry of the right boundary block is $2\theta$.
To keep the off-diagonal coupling small as $\theta\to0$, we set
the affine continuation of $\edit{\nu_j}$ to zero at $j=N-1$. This gives
$\edit{\nu_{N-2}}=-\theta$ and $(W_N)_{N-2,N-1}=-\theta$. The normalization
$\edit{\nu_1}=-1$ then yields
\[
\theta=\frac{1}{N-2},\qquad
\edit{\nu_j}=-1+(j-1)\theta.
\]
With these choices, the right boundary block is
\[
B_R(\rho,\theta)=
\begin{pmatrix}
2\theta & -\theta\\
-\theta & 2\rho+2+2\theta
\end{pmatrix}.
\]

\paragraph{Left boundary.}
The closure $w_{-1}=-3w_1+w_2$ gives
\[
(W_N)_{11}=6\rho-4,\qquad
(W_N)_{12}=-\rho-2+\theta,\qquad
(W_N)_{22}=2+4\theta.
\]
The squared-difference form contributes $2\theta$ to each of
the first two diagonal entries. Subtracting these contributions
gives the left boundary block
\[
B_L(\rho,\theta)=
\begin{pmatrix}
6\rho-4-2\theta & -\rho-2+\theta\\
-\rho-2+\theta & 2+2\theta
\end{pmatrix}.
\]
Since $\theta\to0$ under mesh refinement, nonnegativity of
$B_L(\rho,\theta)$ on arbitrarily fine grids requires
\[
\det B_L(\rho,0)
=2(6\rho-4)-(\rho+2)^2
=(\rho-2)(6-\rho)\ge0.
\]
Thus, within the affine family above, $\rho$ must lie in $[2,6]$.
We choose $\rho=6$, which gives the uniform bounds on $H_N$
proved in Section~\ref{sec:lcbc2-uniform-stability}. At this
value, both boundary blocks have positive leading diagonal
entries and
\[
\det B_L(6,\theta)=\theta(76-5\theta)>0,\qquad
\det B_R(6,\theta)=\theta(28+3\theta)>0
\qquad (0<\theta\le1).
\]
The resulting coefficients are precisely those in
\eqref{eq:lcbc2-stab-H}.

\section*{Declarations}

\subsection*{Funding}
No funding was received for this work.

\subsection*{Competing interests}
The authors declare no competing interests.

\subsection*{Data and code availability}
The MATLAB scripts used to reproduce the numerical
results reported in this article and the digitized crest data used in the comparisons
with Marchant and Smyth~\cite{MarchantSmyth1991} are available at \url{https://github.com/nalhassanieh/kdv-lcbc}.

\bibliographystyle{acm}
\bibliography{biblio}

\end{document}